%% file: main.tex
\documentclass[11pt,a4paper]{article}
\usepackage[T1]{fontenc}
\usepackage[utf8]{inputenc}
\usepackage{lmodern}
\usepackage[a4paper,margin=25mm]{geometry}
\usepackage{amsmath,amssymb,amsthm}
\usepackage{microtype}
\usepackage{booktabs,graphicx,xcolor}
\usepackage{caption}
\usepackage[hidelinks,pdfencoding=auto]{hyperref}
\usepackage{bookmark}
\hypersetup{pdflang={en-GB},pdfdisplaydoctitle=true}
\input{glyphtounicode}
\ifdefined\pdfinfoomitdate\pdfinfoomitdate=1\fi
\ifdefined\pdftrailerid\pdftrailerid{}\fi
\ifdefined\pdfsuppressptexinfo\pdfsuppressptexinfo=15\fi

\allowdisplaybreaks[1]

\newtheorem{theorem}{Theorem}
\newtheorem{corollary}[theorem]{Corollary}
\newtheorem{lemma}[theorem]{Lemma}
\newcommand{\stephead}[1]{\par\addvspace{3pt plus 1pt minus 1pt}%
  \noindent\textit{#1}\enspace\ignorespaces}

\newtheorem{proposition}[theorem]{Proposition}
\theoremstyle{definition}

\theoremstyle{remark}
\newtheorem*{remark}{Remark}
\hypersetup{pdftitle={Local feasibility in Polyamorous Scheduling},pdfauthor={Fabian Fetik},pdfsubject={Centred tests for recurring matchings}}
\title{Local feasibility in Polyamorous Scheduling}
\author{Fabian Fetik}
\date{31 December 2026}
\newcommand{\calendar}[2]{$#1$ & \texttt{#2}}
\input{poly-figures}
\begin{document}
\maketitle
\bookmark[level=0,page=1]{Local feasibility in Polyamorous Scheduling}
\begin{abstract}
In Polyamorous Scheduling, each edge $e$ of a graph has a positive integer deadline $f_e$. A schedule is a sequence of matchings in which each edge $e$ occurs at least once in every $f_e$ consecutive days.

A finite block of matchings is locally valid if the same condition holds for every window contained in the block. Suppose each edge can occur on the middle day of some locally valid block. Different edges may use different blocks. How long must these blocks be to guarantee a schedule?

When the poly density is at most $5/6$, the sharp bound for graphs with up to seven edges is 39 days. With eight edges no uniform bound exists. On a seven-cycle with suitable deadlines, a schedule on the integers allows a pendant edge to be inserted once, yet no such schedule allows two insertions.

For bipartite graphs with at most eight edges, the sharp length is 15 days when the poly density is strictly below $5/6$. Allowing equality raises it to 105 days. A tree attains this bound. We prove the finite upper bounds with computer assistance. For graph classes closed under edge deletion and with a bounded number of edges, we characterise when a uniform test length exists at a given poly density bound. If no such length exists, the required length grows linearly with the largest allowed deadline.
\end{abstract}

\section{Local feasibility}\label{intro}
The path in Mack's example~\cite{mack} admits a schedule of period four, shown in \figref{path}. If the dashed edge $Z=qs$ has deadline $M=1\,000\,000$, the first $999\,999$ days of this schedule satisfy every window condition. No window of length $M$ fits in the block.
\begin{displayblock}{figure}
\pathdiagram
\caption{Repeating $AD,BE,A,E$ meets all four path deadlines and omits the dashed edge $Z$.}\label{fig:path}
\end{displayblock}
Yet the enlarged graph admits no schedule. If $Z$ occurs on day $i\ge1$, both $A$ and $E$ must occur on days $i-1$ and $i+1$. Neither inner edge can occur on any of these three days. Both are therefore due on day $i+2$, but they share the vertex $r$.

These four days fit inside a five-day block centred on a visit to $Z$. How many days on either side of a visit suffice to detect infeasibility in general? In Section~\ref{single} a single visit is compatible with every other deadline on the whole integer line, yet a second visit is impossible.

Throughout, $G=(V,E)$ is a finite simple undirected graph with positive integer deadlines $f_e$ on its edges. A \emph{schedule} is a sequence of matchings on days $0,1,\dots$ in which each edge $e$ occurs at least once in every $f_e$ consecutive days. An instance is \emph{feasible} if it admits a schedule. A finite list of matchings is a \emph{calendar}. It is \emph{locally valid} if, for each edge $e$, every window of $f_e$ days within the calendar contains a visit to $e$. A deadline longer than the block imposes no condition.

\newpage
\subsection{Two tests for feasibility}
For each positive odd integer $l$, the condition $C_e(l)$ means that some locally valid block of $l$ days has $e$ on its middle day.
\begin{itemize}
\item The \emph{separate test} asks for $C_e(l)$ for every edge $e$. Each edge may use its own block.
\item We call an edge of largest deadline a \emph{maximum}. The \emph{maximum test} requires both $C_z(l)$ and feasibility of $G-z$ for one chosen maximum $z$. Ties may be broken arbitrarily.
\end{itemize}
Every feasible instance passes both tests at every odd length, since a sufficiently late visit to each edge supplies the required centre. The converse asks whether passing a test guarantees a schedule. The blocks used to pass the test need not extend to one.

When $M=12$ in \figref{path}, every twelve days must include at least six visits each to $A$ and $E$, three each to $B$ and $D$, and one to $Z$. Ten matchings suffice to meet these counts. In the notation $AD=\{A,D\}$, three copies each of $AD,BE,AE$ and one of $Z$ give the required visits. Ten are necessary since $A,B,Z$ meet at $q$. The counts leave two days to spare, yet no ordering works indefinitely.

The \emph{poly density} measures the fraction of time needed to cover the required rates without regard to order. With $\mathcal M$ the set of matchings and $r_e=1/f_e$, it is
\[
 d=\min\left\{\sum_{Q\in\mathcal M}w_Q :
      w_Q\ge0,\quad\sum_{Q\ni e}w_Q\ge r_e\quad(e\in E)\right\}.
\]

\begin{theorem}\label{main}
Suppose $d\le5/6$. For graphs with one to $m$ edges, \tabref{bounds} gives the least positive odd lengths at which each test implies feasibility. The symbol $\infty$ means that no length works uniformly over the deadlines.
\begin{displayblock}{table}
\begin{tabular}{@{}c cc cc@{}}
\toprule
&\multicolumn{2}{c}{All graphs}&\multicolumn{2}{c}{Bipartite graphs}\\
\cmidrule(lr){2-3}\cmidrule(lr){4-5}
$m$ & Separate & Maximum & Separate & Maximum\\ \midrule
5 & 5 & 5 & 5 & 5\\
6 & 11 & 11 & 9 & 9\\
7 & 39 & 47 & 21 & 21\\
8 & $\infty$ & $\infty$ & 105 & 105\\
$\ge9$ & $\infty$ & $\infty$ & $\infty$ & $\infty$\\
\bottomrule
\end{tabular}
\caption{Sharp test lengths in days for at most $m$ edges and $d\le5/6$. For general graphs with $m=7$, the maximum test needs eight more days than the separate test.}\label{tab:bounds}
\end{displayblock}
For bipartite graphs with one to eight edges, restricting the density to $d<5/6$ reduces both sharp lengths from 105 to 15.
\end{theorem}

A single infeasible instance in Section~\ref{gap} passes the separate test at 37 days and the maximum test at 45. It accounts for both lower bounds in the seven-edge row, since the next odd lengths are 39 and 47. The difference of eight days is as large as the second largest deadline permits.

The bipartite bound of 105 days concerns the location of a visit. The tree in Section~\ref{tree} admits a valid block of 123 days, but its edge of largest deadline cannot occur in the middle of any 105-day block.

\stephead{Successive maximum tests.}
For $d\le5/6$ and at most seven edges, feasibility can be decided by adding edges in order of nondecreasing deadline. Each new edge is then a maximum. Five days suffice for each of the first five tests, 11 for the sixth and 47 for the seventh. Each success establishes the deletion hypothesis for the next test, and all subgraphs satisfy the density bound.

\newpage
\subsection{Poly density}
The definition of $d$ uses the matching-cover formulation in~\cite[Sections~6.1--6.2]{fun}. For nonempty $E$ its value agrees with the matching score in~\cite[Definitions 2.2 and 4.4]{poly}. There the density is the maximum of $1/F(z)$ over probability vectors on $E$, where $F(z)=\max_Q\sum_{e\in Q}z_e f_e$. Maximal matchings suffice since the terms are nonnegative. By linear programming duality, $d$ is the maximum of $s=\sum_e r_e y_e$ over $y\ge0$ with $\sum_{e\in Q}y_e\le1$ for every $Q$. For $s>0$ the vector $z_e=r_e y_e/s$ satisfies $F(z)\le1/s$. Conversely $y_e=z_e f_e/F(z)$ is feasible with $s=1/F(z)$. See also~\cite[Section~2.2]{cover} for covers in general set systems.

If every matching meets $S\subseteq E$ in at most $b$ edges, summing the cover constraints gives
\begin{equation}\label{rank}
                 \sum_{e\in S}r_e\le b d .
\end{equation}
In particular the load $\ell(v)=\sum_{e\ni v}r_e$ at any vertex is at most $d$. For bipartite graphs equality holds at a vertex of maximum load. Indeed, if $N$ clears the denominators of the rates, replacing each edge $e$ by $Nr_e$ parallel copies gives a bipartite multigraph of maximum degree $N\max_v\ell(v)$. By K\H{o}nig's edge colouring theorem its edges partition into that many matchings, each of which receives weight $1/N$ in the cover.

Biktairov et al.~\cite[Theorem~1.2 and Question~6.1]{poly} proved that $d\le1/4$ suffices for feasibility and asked whether $5/6$ suffices. On stars the problem reduces to Pinwheel Scheduling and the answer is yes~\cite[Theorem~1]{kawa}. Mack~\cite{mack} answered their question negatively for general graphs. In his example the load at $q$ gives $d\ge3/4+1/M$. Equality follows by assigning weight $1/4$ to each of $AD,BE,AE$ and $1/M$ to $Z$. Taking $M=2^k$ for $k\ge4$ shows that no bound greater than $3/4$ suffices even when all deadlines are powers of two.

\section{A five-day obstruction}\label{five}
At $d=5/6$ a bipartite graph with 22 edges admits a valid block of 17 days but none of length 18~\cite{tree}. For the first row of \tabref{bounds}, the square with one leaf in \figref{five} suffices.
\begin{proposition}\label{second}
Let $X=pq,A=qr,Y=rs,Z=sp$ form a cycle and let $B=st$ be a pendant edge. If $X,A,Y,Z,B$ have deadlines $3,2,4,M,2$, respectively, with $M\ge12$, then the instance is bipartite, has density $5/6$ and fails $C_Z(5)$.
\end{proposition}
\begin{displayblock}{figure}
\seconddiagram
\caption{The square marks the prescribed visit to $Z$, dots mark forced visits and crosses mark exclusions. The three crosses in the last row violate the deadline of $X$.}\label{fig:five}
\end{displayblock}
\begin{proof}
The bipartition is $\{p,r,t\},\{q,s\}$. The loads at $q$ and $s$ are $5/6$ and $3/4+1/M$, respectively. All other loads are smaller than $5/6$.

The occurrence of $Z$ forces $B$ on days $-1$ and $1$, excluding $Y$ throughout $[-1,1]$. Thus $Y$ must occur on days $-2$ and $2$. Since $A$ meets $Y$ and has deadline two, it must occur on days $-1$ and $1$. Together with $Z$ it excludes $X$ for three consecutive days.
\end{proof}

The block $XB,AZ,XB$ centres $Z$ in three days. Alternating $XY$ and $AB$ supplies the other centres and a schedule after deleting $Z$. Thus both tests accept this infeasible instance at length three.

\newpage
\stephead{The deletion hypothesis.}
Extending the pendant edge $B$ of Proposition~\ref{second} by an edge $W$ of deadline $M+1$ preserves bipartiteness and the maximum load $5/6$. The deletion of $W$ leaves the five-edge obstruction. Yet for every odd $l<M$ the alternation of $XYW$ and $AB$ supplies a block of length $l$ centred on $W$ with no visit to $Z$. Thus $C_W(l)$ alone can hold for arbitrarily large $l$ even at a unique maximum.

By Corollary~4 of the supplement, if $d\le5/6$ and there are at most five edges, $C_z(5)$ alone decides feasibility for any choice of maximum $z$.

\section{Lower bounds on six and seven edges}\label{sharp}
At the lengths in \tabref{short}, no locally valid block can have $X$ at its centre (Appendix~E of the supplement). Shortening the block by two days makes this possible in each case, as \figref{short} shows.
\begin{displayblock}{table}
\small
\begin{tabular}{@{}lllc@{}}\toprule
& Edges & Deadlines & Length\\\midrule
$G_1$ & $oa,ax,oc,od,oe,ox$ & $3,3,4,7,10,140$ & 11\\
$G_2$ & $oa,db,bx,od,oe,ox$ & $2,2,3,5,8,120$ & 9\\
$G_3$ & $oa,ab,bc,od,bx,of,ox$ & $2,3,3,4,6,19,60$ & 21\\\bottomrule
\end{tabular}
\caption{First failing lengths for both tests. The edge order is $A,B,C,D,E,X$ or $A,B,C,D,E,F,X$.}\label{tab:short}
\end{displayblock}
The bipartite graphs $G_2,G_3$ have maximum load $5/6$. In $G_1$ the load at $o$ is $5/6$. Assigning the rates of $A,C,D,E,X$ to $A,BC,BD,BE,X$, respectively, gives a cover of this weight.
\begin{displayblock}{figure}
\shortblocks
\caption{The longest blocks centred on $X$ have 9, 7 and 19 days. A dash marks an empty day.}\label{fig:short}
\end{displayblock}
Since the deadline of $X$ exceeds each block length, \tabref{deletion} supplies every other centre.
\begin{displayblock}{table}
{\small$\begin{array}{ll}
G_1& BE\ A\ BC\ BD\ A\ BC\\
G_2& CE\ AB\ CD\ AB\\
G_3& BF\ AC\ BD\ AE\ AC\ BD\ AC\ AE\ BD\ AC
\end{array}$}
\caption{After deletion of $X$, the rows repeat with periods 6, 4 and 10, respectively.}\label{tab:deletion}
\end{displayblock}

Repeating a calendar gives a schedule exactly when every edge occurs and all cyclic gaps meet the deadlines. In a valid block, each run of absences is shorter than the corresponding deadline. If the vector of current run lengths repeats, the intervening matchings can repeat indefinitely. Only finitely many vectors are possible, so an infeasible instance has bounded block length.

\begin{lemma}\label{crop}
If $C_e(l)$ fails, every locally valid block has length at most $l+f_e-2$.
\end{lemma}
\begin{proof}
In a locally valid block of length $l+f_e-1$, the middle $f_e$ days contain a visit to $e$. At least $(l-1)/2$ days lie on either side of this visit, so $C_e(l)$ holds.
\end{proof}

Suppose $G$ is infeasible but $G-z$ is feasible for a maximum $z$. Let $l,u$ be the first odd lengths at which the separate and maximum tests fail, respectively. If $u>l$, some $e\ne z$ fails $C_e(l)$. Then $f_z\le l$, since otherwise a schedule of $G-z$ would supply the missing centre. Applied to a witness of length $u-2$, Lemma~\ref{crop} gives
\[
                   u-l\le f_e\le f_z\le l .
\]
If $u-l=f_e$, then $f_e$ is even. Each of the middle $f_e-1$ days in this witness centres an $l$-day block, so all omit $e$. Its deadline forces visits at offsets $\pm f_e/2$ from the middle.

\newpage
\subsection{The gap between the two tests}\label{gap}
Both assignments of the same seven deadlines in \tabref{rates} lie within the scope of Mack's computational search~\cite{mack}. Here we determine when each test first fails.
\begin{displayblock}{table}
$\begin{array}{c|rrrrrrr}
      &A&B&C&D&E&F&G\\\hline
 \text{edge} &02&04&13&14&23&24&34\\
 \alpha&2&8&4&5&11&6&3\\
 \beta &2&11&3&4&8&5&6
\end{array}
\qquad
\begin{array}{c|rrrrrrr}
 &AC&BC&AD&BE&DE&CF&AG\\\hline
 \alpha&21&199&419&131&109&440&880\\
 \beta&331&21&549&219&111&528&440
\end{array}$
\caption{Both covers meet every rate exactly. The matching weights on the right are in units of $1/2640$.}\label{tab:rates}
\end{displayblock}
Each pair of digits denotes an edge. Each cover has weight $2199/2640$. Since a matching has at most two edges,~\eqref{rank} gives the same lower bound. Thus $d=733/880<5/6$ in both cases.

\figref{blocks} shows symmetric blocks of 45 days for $\alpha$ and 43 for $\beta$.
\begin{displayblock}{figure}
\reflectedblocks
\caption{All seven edges occur in the middle nine days of both blocks. The squares mark visits to the edges of largest deadline, $E$ in $\alpha$ and $B$ in $\beta$.}\label{fig:blocks}
\end{displayblock}
In $\alpha$ each visit in the shaded interval has at least $22-4=18$ days on either side. Thus every edge can be centred in 37 days, and similarly in 35 days for $\beta$. The blocks restrict to every deletion, so the six-edge bound in Section~\ref{finite} gives feasibility after each deletion. For $\alpha$ without $E$ one period is
\[
 AD\ AG\ AC\ CF\ AG\ AD\ BC\ AG\ AD\ CF\ AG\ BC .
\]
\stephead{Possible middle matchings.}
The \emph{age} of an edge starts at zero and increases by one each day it is absent. A visit resets it to zero~\cite[p.~15:9]{fun}. A block is valid if and only if each age stays below its deadline. Adding compatible visits preserves validity, so maximal matchings suffice.

Let $R_t$ be the set of age vectors reachable from zero in $t$ valid days using maximal matchings. A maximal matching $Q$ can occur in the middle of $2t+1$ days if and only if some $a,b\in R_t$ satisfy
\[
                 a_i+1+b_i<f_i\qquad (i\notin Q).
\]
Reading both halves towards the centre gives $a$ and $b$. For $i\notin Q$ the sum counts consecutive absences across the join. For $i\in Q$ the middle visit breaks the run.

\begin{displayblock}{table}
\small
\begin{tabular}{@{}crrl@{}}
\toprule
Instance & $2t+1$ & $|R_t|$ & Possible maximal middle matchings\\ \midrule
$\alpha$ & 37 & 261 & $AG,BC,CF,DE$\\
         & 39 & 247 & $AG,CF,DE$\\
$\beta$  & 35 & 311 & $AD,AG,BC,CF,DE$\\
         & 37 & 307 & $AD,AG,BC,CF$\\ \bottomrule
\end{tabular}
\caption{At 39 days in $\alpha$ no middle matching contains $B$. At 37 days in $\beta$ none contains $E$.}\label{tab:middle}
\end{displayblock}
Both edges excluded in \tabref{middle} have deadline eight. Lemma~\ref{crop} thus bounds the lengths by $39+8-2=45$ and $37+8-2=43$. The blocks in \figref{blocks} attain both bounds, with $B$ in $\alpha$ and $E$ in $\beta$ at offsets $\pm4$. The maximum test first fails at 47 and 45 days, respectively. The accompanying program \texttt{examples.py} recomputes \tabref{middle} and checks the three exclusions in \tabref{short}. Appendices~E and~F of the supplement prove all five exclusions.
\newpage
\section{Obstructions to uniform bounds}
In Pinwheel Scheduling a cycle through a gap edge in the state graph allows a recurring day off~\cite[Section~2]{pin}. To insert an edge here, only its endpoints need to be free. The following examples realise both obstructions of Theorem~\ref{types} with eight edges and $d\le5/6$.

\subsection{Two edges that cannot recur together}\label{pair}
In any sufficiently long block on the graph in \figref{chords}, an interior visit to $X$ forces two pairs of edges at $p,q$ to alternate every other day. The intervening days carry $bB$, leaving no day for $Y$.

\begin{theorem}\label{two}
For every $M\ge12$ there is an infeasible eight-edge graph of poly density $3/4+1/M$ in which each edge can be placed at any prescribed position of a locally valid block shorter than $M$. The longest locally valid block has length $M+1$.
\end{theorem}
\begin{displayblock}{figure}
\pairdiagram
\caption{Either chord can recur every four days if the other is omitted.}\label{fig:chords}
\end{displayblock}
\begin{proof}
The six-cycle $p,a,A,q,B,b,p$ has deadline four on the edges at $p,q$ and deadline two on $aA,bB$. The chords $X=aB$ and $Y=qb$ both have deadline $M$. The load at $a$ is $3/4+1/M$. A cover attaining this bound assigns weight $1/4$ to each of $U,V,W$ and $1/M$ to $R$, where
\[
 U=\{pa,Aq,bB\},\quad V=\{pb,Bq,aA\},\quad W=\{aA,bB\},\quad R=\{X,Y\}.
\]
Every edge occurs in at least one calendar in \figref{chords}. Shifting the corresponding periodic schedule places that edge anywhere in a block shorter than $M$, since no window for the omitted chord fits in the block.

Suppose $X$ occurs on an interior day $t$ of a block of at least $M$ days. Both $aA,bB$ occur on the adjacent days. Of the two pairs
\[
             P=\{pa,Bq\},\qquad Q=\{pb,Aq\},
\]
neither can contribute an edge on those days. Also $X$ excludes $P$ on day $t$. If $t+2$ exists, the four days from $t-1$ to $t+2$ force $P$ on $t+2$ and hence $Q$ on $t$. If $t+2$ lies outside the block, the reflected window gives the same conclusion at $t$.

Each pair occupies $p$ and $q$ and excludes both $aA$ and $bB$. Hence $aA$ and $bB$ must occur on each neighbouring day. The opposite pair is forced two days later whenever the four-day window fits, and likewise in reverse. Iterating from $t$ forces alternating pairs every second day right up to the ends. On days of the same parity as $t$, the vertex $q$ is occupied. On the opposite parity, including any endpoint of that parity, $bB$ occurs. Since $Y=qb$, every day rules out $Y$.

In $M+2$ days the middle $M$ require $X$ and hence exclude $Y$ throughout the block, a contradiction. A block of $M+1$ days is possible with $R$ at both ends, $W$ next to each end and $U,V$ alternating in between. Every four days contain both $U,V$, each two-day window meets both deadline-two requirements, and both $M$-day windows contain $R$.
\end{proof}
Increasing only the deadline of $X$ gives a unique maximum. The same local witnesses work, and an interior $X$ still precludes $Y$. Thus even a prescribed choice of maximum with feasible deletion gives no uniform length.
\newpage
\subsection{An edge that can occur only once}\label{single}
A visit to $X$ forces $D$ and $A$ on successive days. The pair then recurs every five days.

\begin{theorem}\label{once}
On the seven-cycle with the deadlines in \figref{cycle}, some schedule on the integers leaves vertex 4 free on one day. No such schedule leaves it free on two days. Adding the pendant edge $X$ with any deadline $M\ge12$ gives an infeasible instance of poly density $5/6$.
\end{theorem}
\begin{displayblock}{figure}
\cyclediagram
\caption{The five-day pattern repeats outwards from day zero. Restoring $U,V,W$ whenever free gives $ABCX$, $UVW$ and $BDU$ on days $0,1,2$, respectively.}\label{fig:cycle}
\end{displayblock}
\begin{proof}
Deleting vertex $i$ from the cycle leaves a path with a unique perfect matching $Q_i$. With $X$ added to $Q_4$, weights $(7,7,0,15,5,8,8)/60$ on $Q_0,\ldots,Q_6$ give a cover of weight $5/6$. The edges $A,U,C,D,W,B,V$ receive $(13,30,20,15,30,12,30)/60$ and $X$ receives $5/60$. The load at vertex 2 gives equality.

With no deadline on $X$, the three disjoint edges $U,V,W$ of deadline two can be eliminated. Each remaining letter denotes its set of days. None of the sets
\begin{equation}\label{unions}
                 A\cup C,\qquad A\cup B,\qquad B\cup D\cup X
\end{equation}
contains consecutive days, since they record when $U,V,W$, respectively, are blocked. Conversely, $U,V,W$ can occur whenever free. The only other conflicts are those of $D$ with $C$ and $X$. The pattern in \figref{cycle} satisfies~\eqref{unions} and every cycle deadline.

On the integers every visit to $A$ forces $C$ on the same day, since~\eqref{unions} excludes $C$ on both neighbouring days. If $X$ occurs on day $t$, then $D$ misses $[t-1,t+1]$ and is due at $t\pm2$. Since $D$ conflicts with $C$, neither day can carry $A$. An $A$ at $t+1$ would exclude $B$ at $t$ and $t+2$, while the two visits to $D$ exclude it at $t-1,t+1,t+3$. This leaves five days without $B$. Reflection rules out $A$ at $t-1$, so $A$ and $C$ occur at $t$.
\stephead{The next pair.}
A \emph{start} is a visit to $A$ immediately after $D$. \tabref{starts} shows selected forced visits.
\begin{displayblock}{table}
\startdays
\caption{The next pair $D,A$ (bold) ends three or five days after $X$. Successive starts are five days apart.}\label{tab:starts}
\end{displayblock}
At a start $t$, the visits to $D$ and $A$ exclude $B$ throughout $[t-2,t+1]$, forcing $B$ at $t+2$. Then $C$ at $t$ and $B$ at $t+2$ leave only $t+2$ for $D$ in $[t,t+3]$.

If $X$ occurs at $t$ or $t$ is a start, then $A$ and $C$ occur at $t$ and $D$ at $t+2$. The window $[t+1,t+3]$ forces $C$ at $t+3$. An $A$ there gives the next start. This can happen only after $X$, since a start at $t$ forces $B$ at $t+2$ and so excludes $A$ at $t+3$.

Suppose $A$ misses $t+3$. By~\eqref{unions}, $A$ at $t$ rules out $A$ at $t+1$, and $C$ at $t+3$ rules it out at $t+2$ and $t+4$. Thus $A$ is due at $t+5$, and $C$ occurs with it. In $[t+3,t+7]$ the visits to $D$ and $A$ leave only $t+5$ and $t+7$ for $B$. A $B$ at $t+5$ would exclude $D$ at $t+4,t+6$ while $C$ excludes it at $t+3,t+5$. Hence $B$ occurs at $t+7$, excluding $D$ at $t+6$. This forces $D$ at $t+4$ and gives a start at $t+5$.

The first start follows $X$ by three or five days. Later starts are five days apart. After $X$ or a start on day $t$, $D$ occurs at $t+2$ and, in a five-day gap, also at $t+4$. Each $D$ excludes $X$ on that day and its neighbours. This covers every day from $t+1$ through the next start.

If vertex 4 were free twice, we could insert $X$ twice. In a one-sided schedule for all eight edges, some age vector must recur. Repeating the intervening segment in both directions would give infinitely many visits to $X$.
\end{proof}

The block $[1-M,M-1]$ in \figref{cycle} is locally valid since every $M$-day window in it contains day zero. Each edge occurs on day $0$, $1$ or $2$, with at least $M-3$ days on either side. Thus one block supplies all eight centres at length $2M-5$.

\begin{corollary}[Periodic insertion on at most seven edges]\label{recur}
Let $G$ have at most seven edges including $X$. Fix the other deadlines and assume $d\le5/6$ for some finite deadline on $X$. If a schedule of $G-X$ on the integers admits one insertion of $X$, then some periodic schedule of $G-X$ admits periodic insertions of $X$.
\end{corollary}
\begin{proof}
Raise the deadline of $X$ to at least 40, preserving the density bound. Any 39 days centred on a visit are locally valid since $X$ has no window. Theorem~\ref{main} gives feasibility, and repetition between equal age vectors gives periodicity.
\end{proof}

\subsection{A characterisation of unbounded test lengths}\label{dichotomy}
Fix a nonempty set $R$ of \emph{rare} edges. An \emph{ordinary schedule} meets all deadlines outside $R$. Visits to edges in $R$ are optional. In Sections~\ref{pair} and~\ref{single}, $R$ is $\{X,Y\}$ and $\{X\}$, respectively.
\begin{theorem}\label{types}
Fix a poly density bound and a class of nonempty graphs of bounded edge count, closed under deletion down to one edge. For either test, no uniform length suffices if and only if some graph in the class admits a set $R$ and deadlines outside $R$ with the following properties. Some common finite deadline on $R$ respects the density bound. No periodic ordinary schedule visits all of $R$. Moreover, one of the following holds.
\begin{itemize}
\item $R$ consists of one edge visited by some ordinary schedule on the integers.
\item $|R|\ge2$ and for each $e\in R$ some periodic ordinary schedule visits all of $R\setminus\{e\}$.
\end{itemize}
\end{theorem}
\begin{proof}
Suppose infeasible instances pass at lengths tending to infinity. Take a minimal infeasible subset of each. Separate witnesses restrict to it, and a maximum with feasible deletion must belong to it. Up to isolated vertices and isomorphism there are only finitely many graphs. Pass to a subsequence with a fixed graph and each deadline constant or tending to infinity. Let $R$ contain precisely the latter edges. A periodic ordinary schedule visiting all of $R$ would eventually meet every deadline. The set $R$ is nonempty, since otherwise a long enough block repeats an age vector and gives a periodic schedule.

Raising all deadlines in $R$ to their maximum in one instance preserves the density bound. Deleting any one rare edge leaves a feasible instance by minimality, hence a periodic schedule visiting all the others. A sole rare edge is eventually the unique maximum. Either test gives arbitrarily long blocks centred on it. Since there are finitely many matchings, a diagonal subsequence stabilises on each fixed interval about the centre. Its limit gives the required schedule on the integers.

Conversely, for a sufficiently large common deadline $M$ on $R$, any schedule would yield a periodic one, which is impossible. In the first case the two-sided schedule supplies a block of every odd length $l<M$ about each required visit. In the second case, for each desired centre we can choose a periodic schedule omitting a rare edge other than the one at the centre. In both cases deleting any rare edge leaves a feasible instance for large $M$. Thus both tests pass at every odd length below $M$.
\end{proof}
\newpage
\section{Bipartite graphs with eight and nine edges}\label{bip}
For bipartite graphs of poly density at most $5/6$, a tree already requires the full 105 days in the eight-edge row of Theorem~\ref{main}. With one more edge no uniform bound survives.

\subsection{An eight-edge tree}\label{tree}
In \figref{tree} the path $a,p,b$ joins two stars. The labels give the edge names and deadlines.
\begin{displayblock}{figure}
\treediagram
\caption{The deadlines of $G$ and $H$ leave gaps of two or three days between visits to $H$. The leaves at $a$ and $b$ constrain how often each gap can occur.}\label{fig:tree}
\end{displayblock}
The loads at $p$ and $b$ are $5/6$. The load at $a$ is smaller by just $1/13338$. The right end of the path, with deadlines $2,3$ leading into a star with deadlines $3,3,6$, also occurs in the larger tree of~\cite{tree}. Here the four leaves at $a$ impose a second restriction on the spacing of visits to $H$.

\begin{proposition}\label{treeresult}
The longest locally valid block on the tree has 123 days. The longest odd block centred on $D$ has 103 days, and each other edge can also be centred in a block of this length. Deleting $D$ leaves a feasible instance.
\end{proposition}
\begin{proof}
The two rows of \tabref{tree} give the edges used at $a$ and $b$ on days 0 through 61.
\begin{displayblock}{table}
\small
\begin{tabular}{@{}c@{\quad}l@{}}
$a$ & \texttt{AGBGCGAGGD GGAGGBGGAG AGGCGAGBGG AGDGGAGBGA GGCGAGGBGA GDGGAGBGGA GC}\\
$b$ & \texttt{EFHEHEHFEH EEHFEHEFHE HEFHEHEHFE HEHEFHEHEH FEHEHEFHEH EHFEHEHEFH EH}
\end{tabular}
\caption{Reflection about day 61 gives a block of 123 days. Spaces separate groups of ten days.}\label{tab:tree}
\end{displayblock}
For $A$ through $H$ the first visits fall on days $0,2,4,9,0,1,1,2$ and the largest gaps are $6,13,19,23,3,6,2,3$. All eight edges occur between days 51 and 71 inclusive, so each can be centred in a 103-day block. After deletion of $D$, the periodic rows \texttt{AGGBGGAGGCGG} at $a$ and \texttt{HEF} at $b$ give a schedule.

At the right end of the tree, any five consecutive gaps between visits to $H$ take at least twelve days. At the left end, successive visits to $C$ in a central interval force eight gaps into nineteen days. The two bounds are incompatible over forty consecutive gaps.

\stephead{The lower bound from the right end.}
In a locally valid block of $n\ge103$ days, any two days carrying a left leaf ($A,B,C,D$) or $H$ are at least two days apart. Indeed, $G$ is incompatible with all five edges and is due every two days. The gaps between visits to $H$ are therefore two or three. An interior visit to a left leaf forces $G$ on both neighbouring days, so the three-day window for $H$ forces $H$ on the leaf day itself.

In a gap of two days, $E$ must occur on the intervening day since it has deadline three and meets $H$. Three successive gaps of two would therefore exclude $F$ for seven days. The only sequence of five gaps with at most one three and no $222$ is $22322$. This puts $H$ on relative days $0,2,4,7,9,11$. The two disjoint six-day windows force $F$ on days 5 and 6, leaving no room for $E$ on days 4 through 6. Thus any five consecutive gaps contain at least two threes.
\newpage
\stephead{The spacing imposed by the left leaves.}
The deadline of $A$ limits how closely visits to $B,C,D$ can follow one another. If two such visits occur on days $x<y$ and $[x,y]$ intersects $[5,n-6]$, then $y-x\ge4$. This holds even if both visits are to the same edge.

Indeed, if $y-x<4$, no $A$ fits between the visits. Since $y\ge5$, the first $A$ is due by day $y$ and must precede $x$. Similarly, $x\le n-6$ forces an $A$ after $y$. The nearest flanking visits to $A$ are at most six days apart by its deadline, and at least six days apart because each of the three intervening gaps is at least two. All three gaps are therefore two. Both flanks are interior days since $y\ge5$ and $x\le n-6$, giving the forbidden sequence $222$ for $H$.

The deadline of $B$ now forces a visit to $B$ between any two visits to $C$ or $D$ in $[5,n-6]$. Otherwise the flanking visits to $B$ would be at most 13 days apart, counting $-1,n$ as virtual visits if necessary. If both flanks carry $H$, each of the three intervening distances spans at least two $H$ gaps by the preceding bound. Six gaps take at least $12+2=14$ days. If the left flank lacks $H$, it is at $-1$ or 0 and the right flank carries $H$. The first distance is at least five and the other two together span at least four gaps, hence at least nine days since $222$ is forbidden. The right end is symmetric.

Thus successive visits to $C$ or $D$ in this interval are at least four $H$ gaps apart. In particular they are at least nine days apart.

\stephead{Eight gaps in nineteen days.}
The first visit to $D$ in $[5,n-6]$ is due by day 31. If a visit to $C$ precedes it in this interval, the last such visit falls on a day $L\le31-9$. Otherwise $L$ denotes the first visit to $C$ in the interval, which is due by day 23. The symmetric choice of $R$ at the right end gives
\[
             L\le23,\qquad R\ge n-1-23 .
\]
Between $L$ and $R$ the visits to $C$ and $D$ alternate. A run of two or more $D$'s between $C$'s requires at least twelve $H$ gaps, taking at least $12+12+4=28$ days. This violates the deadline of $C$. The same argument applies to two or more $C$'s between $D$'s, and the choice of the ends removes any surplus initial or final $C$'s.

Each $C,D,C$ segment therefore spans at least eight $H$ gaps in at most 19 days. The first five gaps take at least twelve days and the next three at least seven, so both counts are exact. If there were five consecutive segments, the same forty gaps would admit both partitions in \figref{gaps}. Each tick marks a visit to $H$.
\begin{displayblock}{figure}
\gapdiagram
\caption{Five groups of eight gaps between visits to $H$ would span at most 95 days. Eight groups of five would require at least 96 days.}\label{fig:gaps}
\end{displayblock}
Thus at most four such segments fit between $L$ and $R$. Hence $n-1-46\le R-L\le 4\cdot19=76$, giving $n\le123$.
\stephead{The 105-day bound.}
A visit to $D$ on day 52 of a 105-day block would force twenty $H$ gaps into 47 days. Indeed, both endpoints of $[L,R]$ carry $C$ and lie at least 29 days from day 52. The visits to $C$ bracketing day 52 are at most 19 days apart, so one is within nine days. In that direction the next two visits to $C$ are within 28 and 47 days. Since the endpoint on that side is itself a $C$ beyond distance 28, the third visit still lies in $[L,R]$.

By alternation these three visits span at least $4+8+8=20$ gaps of $H$ from day 52. These require at least $4\cdot12=48$ days, a contradiction. Every longer odd block with the same centre would contain such a 105-day block.
\end{proof}

\newpage
\stephead{Uniqueness on the middle 77 days.}
When the block has 123 days, every inequality in $n-1-46\le R-L\le76$ is tight. Thus $[L,R]=[23,99]$. Its 32 gaps between $H$ visits and the corresponding 33 visits to left leaves are forced. With exponents denoting repetition, they are
\[
                  (22323)^6\,22,\qquad (CABADABA)^4\,C .
\]
For each $0\le j\le6$, the first $5j$ and last $5(6-j)$ gaps together take at least $6\cdot12=72$ days. The remaining pair must therefore be $22$. Each triple between successive pairs begins and ends in a three since $222$ is forbidden. The total of 76 forces the remaining entries to be twos.

Each successive pair in the alternating sequence of $C$ and $D$ spans exactly four gaps. The intervening $B$ is two gaps from either end. Every remaining $H$ visit must carry $A$, since omitting it would leave at least $2+4+2$ days between flanking visits to $A$. All other days carry $G$. At each $22$ starting on day $t$, the two intervening days carry $E$, forcing $F$ at $t-1,t+5$ by the six-day windows. This fixes one $F$ in each gap of three, leaving the other free day for $E$. Hence both rows are determined throughout the interval.

\subsection{A nine-edge obstruction}\label{nine}
In the bipartite graph of \figref{nine}, a visit to $S$ forces a four-day pattern that prevents $R$ from recurring. The two parts are $\{0,1,2,3\}$ and $\{4,5,6\}$.
\begin{displayblock}{figure}
\ninediagram
\caption{The dashed edges $R$ and $S$ have deadline $M\ge24$. Both meet $A$, and $S$ also meets $C$. A visit to $S$ therefore blocks both edges of deadline two.}\label{fig:nine}
\end{displayblock}
The largest load is $5/6$, attained in particular at 3 and 5. The following four-day calendars omit $S$ and $R$ respectively.
\[
    DER\quad ACF\quad BGC\quad ACF
    \qquad\qquad
    DG\quad ACF\quad BES\quad ACF
\]
Repeating either calendar gives a schedule after the corresponding deletion. Every edge appears in at least one calendar, so both tests pass at every odd length below $M$.

In any schedule, a visit to $S$ after the first day forces $A,C$ on both neighbouring days. Neither $D$ nor $G$ can occur on these three days, so both are due the next day. Let $i$ denote this day.

Both days adjacent to day $i$ carry $C$. Thus $E$ misses $i-1,i,i+1$ and occurs at $i\pm2$. These visits and $G$ at $i$ force $F$ at $i\pm1$, and hence $B$ at $i+2$. Now $D$ cannot occur next to $E$ since this would exclude $C$ on two consecutive days. It also misses $i+2$ because of $B$. Thus $D$ is due at $i+4$. Since $F$ meets both $E$ and $D$, it must occur at $i+3$, forcing $G$ at $i+4$.

The pattern $DG,F,BE,F$ therefore repeats from day $i$ onwards, possibly with additional edges. On the $DG$ and $BE$ days, $R$ conflicts with $G$ and $B$, respectively. Each intervening day is adjacent to a visit to $G$, so a visit to $R$ then would exclude $A$ on two consecutive days. This excludes $R$ from day $i$ onwards, contrary to its deadline.

\newpage
\section{The finite upper bounds}\label{finite}
Throughout this section $d\le5/6$. Two certificates establish the finite upper bounds in Theorem~\ref{main}, one for graphs with at most seven edges and one for bipartite graphs with eight. \tabref{lengths} compares the longest passing lengths with the longest locally valid blocks.
\begin{displayblock}{table}
\begin{tabular}{@{}lrrr@{}}
\toprule
&\multicolumn{2}{c}{Longest passing length}& Longest valid\\
\cmidrule(lr){2-3}
Instance & Separate & Maximum & block\\ \midrule
$\alpha$ (Section~\ref{gap}) & 37 & 45 & 45\\
$\beta$ (Section~\ref{gap}) & 35 & 43 & 43\\
Tree (Section~\ref{tree}) & 103 & 103 & 123\\
\bottomrule
\end{tabular}
\caption{In $\alpha$ and $\beta$ a longest block can be centred on the edge of largest deadline. On the tree, requiring $D$ at the centre reduces the longest odd length from 123 to 103 days.}\label{tab:lengths}
\end{displayblock}
For each test the next odd length is the first failure. On the tree this is 105 days.

\subsection{Minimal infeasible instances}
Every infeasible instance contains an inclusion-minimal infeasible subset of edges. A locally valid block centred on $e$ remains so on any subset containing $e$. A maximum whose deletion restores feasibility belongs to every such minimal subset and remains a maximum there. Thus the subset inherits the density bound and any test the instance passes.

In a minimal infeasible instance every deletion restores feasibility. One missing centre suffices for the separate test to fail. For the maximum test to fail regardless of ties, no edge of largest deadline may admit a centre.

The graph is connected apart from isolated vertices, since components can be scheduled independently. Every connected graph can be built from one edge by adding one edge and at most one new vertex at a time, starting with a spanning tree. Up to isomorphism this gives 131 connected types with at most seven edges and 94 bipartite types with eight. The eight-edge star is feasible by~\cite[Theorem~1]{kawa}.

The \emph{conflict graph} $H=L(G)$ has one vertex, or task, for each edge of $G$. Two tasks are adjacent if their edges meet. Matchings in $G$ are independent sets in $H$. If the open neighbourhoods of distinct tasks satisfy $N_i\subseteq N_j$, then $i,j$ are compatible. For $f_i\ge f_j$ a schedule after deletion of $i$ would extend to the full graph by including $i$ on every visit to $j$. Thus minimality forces $f_i<f_j$ and excludes equal neighbourhoods.

The lexicographically least deadline vector under the automorphisms of $H$ satisfies $f_i\le f_{\pi(i)}$ at the first index $i$ moved by each nonidentity automorphism $\pi$. These inequalities retain a representative of every orbit.

\subsection{Finite ranges for the deadlines}
By~\eqref{rank} each deadline is at least two. The first certificate uses a cap of $K=48$ and the second a cap of $K=64$. The entry $\min\{f_i,K\}$ records $f_i$ exactly below the cap. An entry of $K$ represents \emph{every} deadline at least $K$, so two distinct deadlines may have equal entries.

Such an edge still contributes a positive rate, however large its deadline. Hence for any set $S$ of matching number $b$,~\eqref{rank} gives
\[
             \sum_{i\in S,\ f_i<K}\frac1{f_i}\ \le\ \frac{5b}{6},
      \qquad\text{strict if any entry in $S$ is capped.}
\]
Both certificates apply this bound to maximal cliques of $H$, where $b=1$. The first also applies it to sets of at least five edges with matching number two.

\newpage
\subsection{Certificates for ranges of deadlines}\label{certificate}
For a graph with $n$ edges the capped deadlines lie in the integer box $[2,K]^n$. In a subbox $[a,h]$ each entry ranges from $a_i$ to $h_i$. The two corners play different roles.

The load bounds are easiest to satisfy at $h$. Failure there excludes the whole box. A value of one coordinate is excluded if a bound fails with all others at their upper endpoints. These checks and the deadline comparisons narrow the ranges.

At $a$ the deadlines are hardest to meet. A periodic calendar for $a$ works throughout the box. \figref{box} illustrates this with the calendar from \figref{path} and fixed deadlines $f_A=f_E=2$.
\begin{displayblock}{figure}
\boxdiagram
\caption{The gaps of four days for $B$ and $D$ give the lower corner $a=(4,4)$. Every step up or to the right relaxes a deadline, so the same calendar works at all nine points.}\label{fig:box}
\end{displayblock}

A cut in one coordinate splits a box in two. A certificate can also settle a \emph{face} by fixing some coordinates at their lower endpoints. The other points fall into disjoint boxes according to the first of these coordinates that increases.

\stephead{A failed centre on a proper subset.}
In Section~\ref{five}, the five-day contradiction at $Z$ survives deletion of $W$. More generally, suppose the windows on a set $S$ already rule out a centre at $i$ in $l$ days. If $j\notin S\cup\{i\}$, the instance cannot be minimal. A schedule after deletion of $j$ would supply the missing block around a late visit to $i$.

The same exclusion holds throughout a face fixing the deadlines in $S$. It can even cover a whole box. If $C_i(l)$ fails at $h$ and $h_j>l$ for some $j\ne i$, then $j$ has no window there. After deletion of $j$, tightening the other deadlines cannot restore the missing centre.

\stephead{The maximum test.}
On the remaining faces the certificates test every maximum. If none can be centred in $l$ days, both tests fail at $l$ and every greater odd length by restriction to the middle $l$ days.

For graphs with at most seven edges, each such face has a length $l<48$ at which every maximum fails at the lower corner $a$. Only entries $a_i\le l$ give rise to windows, and these entries are fixed on the face. If no deadline exceeds $l$, the face is a single point. If just one exceeds $l$, it remains the unique maximum throughout the face. If two or more exceed $l$, one of these edges differs from the tested maximum. Deleting it leaves the same failed centre, excluding minimality.

For bipartite graphs with eight edges the test can reach 105 days, beyond the cap of 64. At least seven entries are fixed below 64. If one entry is free, the certificate tests every value allowed by the load bounds. At the cap this edge is the unique maximum. Every window of at least 64 days contains the middle day, since at most 52 days lie on either side. A visit there meets the deadline for every value at or above the cap.

The centre tests use the age recurrence in Section~\ref{gap}. Any matching on the retained edges extends to a maximal matching of the full graph. Only componentwise minimal age vectors are needed, since decreasing any age preserves every possible continuation and the inequality across the join.

\stephead{Bipartite graphs below $5/6$.}
For $d<5/6$ the uncapped rates in each clique must sum to less than $5/6$. We need this check only on faces where we test maxima. In the first certificate each sum is smallest at the upper corner of the face, with fixed entries $a_i$ and free entries $h_i$. A sum of at least $5/6$ there excludes the whole face. On every bipartite face left after this check and the minimality test, the maximum test fails at some odd length $l\le7$. On the faces tested for maxima in the second certificate, the recurrence rules out every maximum as a centre in 15 days wherever the strict inequalities hold. Thus 15 days suffice for both tests.

\newpage
\subsection{The exceptional instances}\label{cap}
The directories \texttt{verification/finite} and \texttt{verification/bipartite} each contain a certificate and two programs that check its coverage of all cases left by the preceding reductions.

\stephead{At most seven edges.}
The first certificate gives the upper bounds in Theorem~\ref{main} through six edges and the 21-day bound for bipartite graphs with seven edges. For seven edges, only two faces can still contain an infeasible instance passing the maximum test at 37 days.

Both faces fix all seven deadlines below 48, giving precisely $\alpha$ and $\beta$ of Section~\ref{gap}. The graph of compatible pairs is the five-cycle $A,C,B,E,D,A$ with leaves $F$ at $C$ and $G$ at $A$. Its only nonidentity symmetry swaps $A,C$, $B,D$ and $F,G$. This symmetry is induced by swapping vertices $0,1$ and $2,3$ in the original graph.

By the six-edge bound, any infeasible instance with at most seven edges passing either test at 37 days is already minimal. Thus $\alpha$ and $\beta$ are the only infeasible instances in this range passing the maximum test at 37 days, up to isomorphism and isolated vertices. By Section~\ref{gap} their first failing lengths are $(39,47)$ and $(37,45)$, respectively. Only $\alpha$ passes the separate test at 37 or the maximum test at 45.

\stephead{Bipartite graphs with eight edges.}
By the 21-day bound, an infeasible bipartite instance with eight edges that passes either test at 103 days must be minimal. The second certificate leaves exactly 17 instances admitting a 103-day block centred on a maximum. All their deadlines are below 64. In each instance every edge can be centred at 103 days and no maximum can be centred at 105.

Up to isomorphism and isolated vertices, these are the tree in \figref{tree} and its variants obtained by identifying left leaf vertices with distinct right leaf vertices. The only forbidden pair consists of the ends of $A$ and $E$.
The only new conflicts are the chosen pairs. The graph stays bipartite and each new vertex has load at most $1/2$. In the 123-day block a left and a right leaf occur together only on the first and last days, both times as $AE$. No such pair occurs in the calendar without $D$. Thus the 103-day blocks and the deletion schedule remain valid. Adding conflicts cannot restore feasibility or a missing centre.

There are seven single identifications and nine double identifications. Together with the tree these give distinct instances. The vertices of degrees five and three determine $a,b$. At $a$ all deadlines differ. At $b$ exactly one of the two edges of deadline three meets $G$.

The conflicts determine the original graphs. In a simple bipartite graph every clique of three or more edges is a star. The cliques $ABCDG$ and $EFH$ determine distinct centres. Since $G,H$ meet without either meeting all edges of the other star, they share an outside vertex $p$. All further conflicts between stars are leaf identifications.

\stephead{Sharpness below $5/6$.}
The square $a,p,r,b,a$ has successive edges $B,E,F,D$, with pendant edges $A,C,Z$ at $a$ and $G$ at $b$. The deadlines in the order $A,B,C,D,E,F,G,Z$ are $3,4,7,10,2,5,2,210$. The maximum load is $349/420$ at $a$. Both tests pass at 13 days by \tabref{strict}. Since $f_Z>13$, any edge other than $Z$ can be centred in a 13-day segment of the periodic schedule.
\begin{displayblock}{table}
{\small$\begin{array}{l}
 BG\ DE\ AEG\ CEG\ BF\ AEG\ FZ\ AEG\ BF\ CEG\ AEG\ DE\ BG\\
 AEG\ BG\ DE\ AEG\ BF\ AEG\ CEG\ BG\ AEG\ CF
\end{array}$}
\caption{The first row places $Z$ at the centre of a 13-day block. Repeating the ten days in the second row gives a schedule after deleting $Z$.}\label{tab:strict}
\end{displayblock}
The recurrence of Section~\ref{gap} excludes $Z$ at 15 days. This proves Theorem~\ref{main}.\hfill$\square$
\newpage
\section{Growth of the test lengths}
For a class and poly density bound as in Theorem~\ref{types}, let $L(M)$ and $Z(M)$ denote the least sufficient odd lengths for the separate and maximum tests when all deadlines are at most a positive integer $M$. These lengths exist since only finitely many instances remain up to isolated vertices and isomorphism, and every infeasible instance has bounded block length.

\begin{theorem}\label{linear}
For every $M$,
\[
                 L(M)\le Z(M)\le 2L(M)-1 .
\]
Either both lengths stay bounded or $L(M),Z(M)=\Theta(M)$ as $M\to\infty$.
\end{theorem}
\begin{proof}
If an infeasible instance passes the separate test, so does any minimal infeasible subset. In that subset every deletion restores feasibility, so the maximum test passes for every choice of maximum. Hence $L(M)\le Z(M)$. For an infeasible instance with a chosen maximum whose deletion is feasible, Section~\ref{sharp} gives $u\le 2l-1$ since $u-l$ is even and $l$ odd. The second inequality follows from $l\le L(M)$.

If no uniform length suffices, the construction in Theorem~\ref{types} passes both tests at every odd length below $M$ for all sufficiently large $M$. Hence $L(M)\ge M$.

Suppose there were infeasible instances with blocks of length $n$ and $n/M$ unbounded. As in Theorem~\ref{types}, some subsequence has a fixed graph, $n/M\to\infty$ and each deadline either fixed or tending to infinity. The fixed deadlines alone give a finite number $P$ of possible age vectors. In one such instance with $n\ge PM$, two of the $P+1$ vectors after $0,M,\ldots,PM$ days must agree. The segment between them can be repeated without violating any fixed deadline. It has length at least $M$, so it contains every edge. The length of this segment is now fixed, while all remaining deadlines tend to infinity. Its repetitions therefore give a schedule for every sufficiently late instance, a contradiction. Even without a prescribed centre, valid blocks on infeasible instances have length $O(M)$.
\end{proof}
\begingroup
\small
\noindent\textbf{Use of AI tools.}\enspace
ChatGPT and Codex were used to develop and review the mathematical
arguments, check the references, and prepare the manuscript and
the accompanying scripts.

\par\smallskip\noindent\textbf{License.}\enspace
The article, supplement, figures, documentation and certificates are licensed under \href{https://creativecommons.org/licenses/by/4.0/}{CC BY 4.0}. The accompanying software is licensed under \href{https://opensource.org/license/mit}{MIT}.
\par\endgroup

\clearpage
\input{supplement}

\end{document}

%% file: poly-figures.tex
\newenvironment{displayblock}[1]{%
  \par\addvspace{6pt plus 1pt minus 1pt}\noindent
  \begin{minipage}{\linewidth}%
  \normalfont\centering\captionsetup{type=#1,position=bottom}%
}{%
  \end{minipage}\par\addvspace{7pt plus 1pt minus 1pt}%
  \ignorespacesafterend}
\newcommand{\figref}[1]{\hyperref[fig:#1]{Figure~\ref*{fig:#1}}}
\newcommand{\tabref}[1]{\hyperref[tab:#1]{Table~\ref*{tab:#1}}}

\definecolor{ink}{rgb}{.10,.20,.27}
\definecolor{jade}{rgb}{.00,.38,.38}
\definecolor{rust}{rgb}{.65,.21,.10}
\newcommand{\artline}[1]{\put(0,0){\pdfliteral{q 0.1 0.2 0.27 RG 1.15 w 1 J 1 j #1 Q}}}
\newcommand{\artlabel}[3]{\put(#1,#2){\makebox(0,0){#3}}}

\newcommand{\pathdiagram}{\begingroup\small\setlength{\unitlength}{1bp}%
\begin{picture}(450,79)
\artline{ 14 23 m 222 23 l S}
\artline{.65 .21 .10 RG [3 3] 0 d 66 23 m 78 65 158 65 170 23 c S}
\artnode{14}{23}
\artlabel{14}{12}{\color{ink}$p$}
\artnode{66}{23}
\artlabel{66}{12}{\color{ink}$q$}
\artnode{118}{23}
\artlabel{118}{12}{\color{ink}$r$}
\artnode{170}{23}
\artlabel{170}{12}{\color{ink}$s$}
\artnode{222}{23}
\artlabel{222}{12}{\color{ink}$t$}
\artlabel{40}{33}{\color{jade}$A\,{:}\,2$}
\artlabel{92}{33}{\color{jade}$B\,{:}\,4$}
\artlabel{144}{33}{\color{jade}$D\,{:}\,4$}
\artlabel{196}{33}{\color{jade}$E\,{:}\,2$}
\artlabel{118}{66}{\color{rust}$Z\,{:}\,M$}
\pathcalendar
\end{picture}\endgroup}
\newcommand{\firstdiagram}{\begingroup\small\setlength{\unitlength}{1bp}%
\begin{picture}(450,90)
\artline{ 14 29 m 222 29 l S}
\artline{.65 .21 .10 RG [3 3] 0 d 66 29 m 78 71 158 71 170 29 c S}
\artnode{14}{29}
\artlabel{14}{18}{\color{ink}$p$}
\artnode{66}{29}
\artlabel{66}{18}{\color{ink}$q$}
\artnode{118}{29}
\artlabel{118}{18}{\color{ink}$r$}
\artnode{170}{29}
\artlabel{170}{18}{\color{ink}$s$}
\artnode{222}{29}
\artlabel{222}{18}{\color{ink}$t$}
\artlabel{40}{39}{\color{jade}$A\,{:}\,2$}
\artlabel{92}{39}{\color{jade}$B\,{:}\,4$}
\artlabel{141}{39}{\color{jade}$D\,{:}\,4\to\mathbf{5}$}
\artlabel{196}{39}{\color{jade}$E\,{:}\,2$}
\artlabel{118}{72}{\color{rust}$Z\,{:}\,M$}
\artline{.78 .83 .85 RG .45 w 276 73 m 443 73 l 292 2 m 292 89 l S}
\artlabel{307}{81}{\color{ink}$-2$}
\artlabel{337}{81}{\color{ink}$-1$}
\artlabel{367}{81}{\color{ink}$0$}
\artlabel{397}{81}{\color{ink}$1$}
\artlabel{427}{81}{\color{ink}$2$}
\artlabel{280}{66}{\color{rust}$Z$}
\artlabel{367}{66}{\color{rust}$\blacksquare$}
\artlabel{280}{52}{\color{ink}$A$}
\artlabel{337}{52}{\color{jade}$\bullet$}
\artlabel{367}{52}{\color{ink}$\times$}
\artlabel{397}{52}{\color{jade}$\bullet$}
\artlabel{280}{38}{\color{ink}$E$}
\artlabel{337}{38}{\color{jade}$\bullet$}
\artlabel{367}{38}{\color{ink}$\times$}
\artlabel{397}{38}{\color{jade}$\bullet$}
\artlabel{280}{24}{\color{ink}$B$}
\artlabel{307}{24}{\color{jade}$\bullet$}
\artlabel{337}{24}{\color{ink}$\times$}
\artlabel{367}{24}{\color{ink}$\times$}
\artlabel{397}{24}{\color{ink}$\times$}
\artlabel{427}{24}{\color{jade}$\bullet$}
\artlabel{280}{10}{\color{ink}$D$}
\artlabel{307}{10}{\color{ink}$\times$}
\artlabel{337}{10}{\color{ink}$\times$}
\artlabel{367}{10}{\color{ink}$\times$}
\artlabel{397}{10}{\color{ink}$\times$}
\artlabel{427}{10}{\color{ink}$\times$}
\end{picture}\endgroup}
\newcommand{\seconddiagram}{\begingroup\small\setlength{\unitlength}{1bp}%
\begin{picture}(450,90)
\artline{.65 .21 .10 RG [3 3] 0 d 125 69 m 125 20 l S}
\artline{ 125 69 m 43 69 l 43 20 l 125 20 l 210 20 l S}
\artnode{125}{69}
\artlabel{134}{74}{\color{ink}$p$}
\artnode{43}{69}
\artlabel{34}{74}{\color{ink}$q$}
\artnode{43}{20}
\artlabel{34}{15}{\color{ink}$r$}
\artnode{125}{20}
\artlabel{125}{10}{\color{ink}$s$}
\artnode{210}{20}
\artlabel{210}{10}{\color{ink}$t$}
\artlabel{84}{80}{\color{jade}$X\,{:}\,3$}
\artlabel{23}{44}{\color{jade}$A\,{:}\,2$}
\artlabel{84}{9}{\color{jade}$Y\,{:}\,4$}
\artlabel{168}{31}{\color{jade}$B\,{:}\,2$}
\artlabel{148}{47}{\color{rust}$Z\,{:}\,M$}
\artline{.78 .83 .85 RG .45 w 276 73 m 443 73 l 292 2 m 292 89 l S}
\artlabel{307}{81}{\color{ink}$-2$}
\artlabel{337}{81}{\color{ink}$-1$}
\artlabel{367}{81}{\color{ink}$0$}
\artlabel{397}{81}{\color{ink}$1$}
\artlabel{427}{81}{\color{ink}$2$}
\artlabel{280}{66}{\color{rust}$Z$}
\artlabel{367}{66}{\color{rust}$\blacksquare$}
\artlabel{280}{52}{\color{ink}$B$}
\artlabel{337}{52}{\color{jade}$\bullet$}
\artlabel{367}{52}{\color{ink}$\times$}
\artlabel{397}{52}{\color{jade}$\bullet$}
\artlabel{280}{38}{\color{ink}$Y$}
\artlabel{307}{38}{\color{jade}$\bullet$}
\artlabel{337}{38}{\color{ink}$\times$}
\artlabel{367}{38}{\color{ink}$\times$}
\artlabel{397}{38}{\color{ink}$\times$}
\artlabel{427}{38}{\color{jade}$\bullet$}
\artlabel{280}{24}{\color{ink}$A$}
\artlabel{307}{24}{\color{ink}$\times$}
\artlabel{337}{24}{\color{jade}$\bullet$}
\artlabel{397}{24}{\color{jade}$\bullet$}
\artlabel{427}{24}{\color{ink}$\times$}
\artlabel{280}{10}{\color{ink}$X$}
\artlabel{337}{10}{\color{ink}$\times$}
\artlabel{367}{10}{\color{ink}$\times$}
\artlabel{397}{10}{\color{ink}$\times$}
\end{picture}\endgroup}
\newcommand{\familydiagram}{\begingroup\small\setlength{\unitlength}{1bp}%
\begin{picture}(450,91)
\artlabel{57}{6}{\color{ink}$\mathrm{I}$}
\artline{ 15 41 m 99 41 l S}
\artnode{57}{74}
\artlabel{57}{84}{\color{ink}$Z$}
\artline{ 57 74 m 15 41 l S}
\artline{.23 .33 .38 RG 1.35 w [0.2 3.1] 0 d 57 74 m 71 41 l S}
\artline{ 57 74 m 99 41 l S}
\artnode{15}{41}
\artlabel{15}{31}{\color{ink}$1$}
\artnode{43}{41}
\artlabel{43}{31}{\color{ink}$2$}
\artnode{71}{41}
\artlabel{71}{31}{\color{ink}$3$}
\artnode{99}{41}
\artlabel{99}{31}{\color{ink}$4$}
\artlabel{169}{6}{\color{ink}$\mathrm{II}$}
\artline{ 127 41 m 211 41 l S}
\artnode{169}{74}
\artlabel{169}{84}{\color{ink}$Z$}
\artline{ 169 74 m 127 41 l S}
\artline{ 169 74 m 155 41 l S}
\artline{ 169 74 m 183 41 l S}
\artline{ 169 74 m 211 41 l S}
\artnode{127}{41}
\artlabel{127}{31}{\color{ink}$1$}
\artnode{155}{41}
\artlabel{155}{31}{\color{ink}$2$}
\artnode{183}{41}
\artlabel{183}{31}{\color{ink}$3$}
\artnode{211}{41}
\artlabel{211}{31}{\color{ink}$4$}
\artlabel{281}{6}{\color{ink}$\mathrm{III}$}
\artline{ 239 41 m 323 41 l S}
\artnode{281}{74}
\artlabel{281}{84}{\color{ink}$Z$}
\artline{ 281 74 m 239 41 l S}
\artline{ 281 74 m 267 41 l S}
\artline{ 281 74 m 295 41 l S}
\artline{ 281 74 m 323 41 l S}
\artnode{239}{41}
\artlabel{239}{31}{\color{ink}$1$}
\artnode{267}{41}
\artlabel{267}{31}{\color{ink}$2$}
\artnode{295}{41}
\artlabel{295}{31}{\color{ink}$3$}
\artnode{323}{41}
\artlabel{323}{31}{\color{ink}$4$}
\artlabel{393}{6}{\color{ink}$\mathrm{IV}$}
\artline{ 351 41 m 435 41 l S}
\artline{ 379 41 m 384 12 426 12 435 41 c S}
\artnode{393}{74}
\artlabel{393}{84}{\color{ink}$Z$}
\artline{ 393 74 m 351 41 l S}
\artline{ 393 74 m 379 41 l S}
\artline{ 393 74 m 407 41 l S}
\artline{ 393 74 m 435 41 l S}
\artnode{351}{41}
\artlabel{351}{31}{\color{ink}$1$}
\artnode{379}{41}
\artlabel{373}{31}{\color{ink}$2$}
\artnode{407}{41}
\artlabel{407}{31}{\color{ink}$3$}
\artnode{435}{41}
\artlabel{441}{31}{\color{ink}$4$}
\end{picture}\endgroup}
\makeatletter
\newcount\dayoffset
\newcommand{\shortrow}[4]{%
  \artlabel{10}{#2}{$G_{#1}$}%
  \dayoffset=-#3\relax
  \def\showday##1{\@tfor\dayedge:=##1\do{\if X\dayedge\textcolor{rust}{\mathbf{X}}\else\dayedge\fi}}%
  \@for\daypair:=#4\do{%
    \artlabel{\the\numexpr236+22*\dayoffset\relax}{#2}{%
      $\expandafter\showday\expandafter{\daypair}$}%
    \advance\dayoffset by 1\relax}}
\newcommand{\shortblocks}{\begingroup\small\color{ink}\setlength{\unitlength}{1bp}%
\begin{picture}(450,62)
\artline{.72 .79 .81 RG .4 w 23 38 m 131 38 l 23 23 m 153 23 l S}
\artline{.936 .964 .968 rg 137 31 198 14 re f 159 16 154 14 re f 27 1 418 14 re f}
\artline{.99 .938 .902 rg 225 1 22 44 re f .65 .21 .10 RG .7 w 225 1 22 44 re S}
\@for\tick:=-9,-8,-7,-6,-5,-4,-3,-2,-1,0,1,2,3,4,5,6,7,8,9\do{%
  \artlabel{\the\numexpr236+22*\tick\relax}{54}{\footnotesize$\tick$}}
\shortrow{1}{38}{4}{A,BC,BD,A,X,BC,A,-,BE}
\shortrow{2}{23}{3}{AB,CD,AB,BX,AC,AB,D}
\shortrow{3}{8}{9}{CD,AE,BF,AC,BD,AC,AE,BD,AC,BX,AC,BD,AE,AC,BD,AC,BF,AC,DE}
\end{picture}\endgroup}
\newcommand{\visitdot}[4]{%
  \begingroup
  \def\visitmark{\color{jade}\circle*{3.1}}%
  \ifnum\dayoffset=0\relax\if#1#4%
    \def\visitmark{\color{rust}\makebox(0,0){\rule{4.3bp}{4.3bp}}}%
  \fi\fi
  \put(#2,\the\numexpr#3+\csname row#1\endcsname\relax){\visitmark}%
  \endgroup}
\def\showpair#1#2#3#4#5{%
  \visitdot{#1}{#3}{#4}{#5}\visitdot{#2}{#3}{#4}{#5}}
\newcommand{\symrow}[4]{%
  \artlabel{6}{#2}{$#1$}%
  \@tfor\lettername:=ABCDEFG\do{%
    \artlabel{23}{\the\numexpr#2+\csname row\lettername\endcsname\relax}{\footnotesize$\lettername$}}%
  \dayoffset=0\relax
  \@for\daypair:=#4\do{%
    \expandafter\showpair\daypair{\the\numexpr239+9*\dayoffset\relax}{#2}{#3}%
    \ifnum\dayoffset>0
      \expandafter\showpair\daypair{\the\numexpr239-9*\dayoffset\relax}{#2}{#3}%
    \fi
    \advance\dayoffset by 1\relax}}
\newcommand{\reflectedblocks}{\begingroup\small\color{ink}\setlength{\unitlength}{1bp}%
\begin{picture}(450,136)
\artline{.96 .976 .978 rg 36.5 64 405 56 re f 45.5 2 387 56 re f}
\artline{.886 .934 .93 rg 198.5 64 81 56 re f 198.5 2 81 56 re f}
\artline{.99 .92 .88 rg 234.5 64 9 56 re f 234.5 2 9 56 re f}
\artline{.74 .82 .83 RG .4 w 198.5 64 81 56 re S 198.5 2 81 56 re S}
\artline{.65 .21 .10 RG .65 w 234.5 64 9 56 re S 234.5 2 9 56 re S}
\@for\tick:=-22,-16,-12,-8,-4,0,4,8,12,16,22\do{%
  \artlabel{\the\numexpr239+9*\tick\relax}{129}{\footnotesize$\tick$}}
\symrow{\alpha}{92}{E}{DE,AG,CF,AG,BC,AD,AG,AC,CF,AG,DE,AG,BC,AG,CF,AD,AG,CF,AD,AG,BE,AC,AG}
\symrow{\beta}{30}{B}{BC,AD,CF,AG,DE,AC,CF,AD,BC,AG,CF,AD,DE,AC,CF,AG,AD,CF,AD,BE,AC,AG}
\end{picture}\endgroup}
\makeatother
\newcommand{\pairdiagram}{\begingroup\small\setlength{\unitlength}{1bp}%
\begin{picture}(450,112)
\artline{.65 .21 .10 RG [3 3] 0 d 48 92 m 119 20 l 155 56 m 48 20 l S}
\artline{ 12 56 m 48 92 l 119 92 l 155 56 l 119 20 l 48 20 l 12 56 l S}
\artnode{12}{56}
\artlabel{4}{56}{\color{ink}$p$}
\artnode{48}{92}
\artlabel{41}{100}{\color{ink}$a$}
\artnode{119}{92}
\artlabel{126}{100}{\color{ink}$A$}
\artnode{155}{56}
\artlabel{164}{56}{\color{ink}$q$}
\artnode{119}{20}
\artlabel{124}{10}{\color{ink}$B$}
\artnode{48}{20}
\artlabel{43}{10}{\color{ink}$b$}
\artlabel{20}{82}{\color{jade}$4$}
\artlabel{20}{31}{\color{jade}$4$}
\artlabel{147}{82}{\color{jade}$4$}
\artlabel{147}{31}{\color{jade}$4$}
\artlabel{83}{102}{\color{jade}$2$}
\artlabel{83}{10}{\color{jade}$2$}
\artlabel{60}{65}{\color{rust}$X$}
\artlabel{118}{34}{\color{rust}$Y$}
\artlabel{320}{56}{\begin{tabular}{@{}ccc@{}}\toprule
Day & Omit $X$ & Omit $Y$\\\midrule
1 & $pb,Bq,aA$ & $pa,Bq$\\
2 & $pa,Aq,bB$ & $aA,bB$\\
3 & $aA,Y$ & $pb,Aq,X$\\
4 & $pa,Aq,bB$ & $aA,bB$\\\bottomrule
\end{tabular}}
\end{picture}\endgroup}
\newcommand{\cyclediagram}{\begingroup\small\setlength{\unitlength}{1bp}%
\begin{picture}(450,123)
\artline{.65 .21 .10 RG [3 3] 0 d 132 42 m 190 42 l S}
\artline{ 15 61 m 42 98 l 103 98 l 132 76 l 132 42 l 90 17 l 37 17 l 15 61 l S}
\artnode{15}{61}
\artlabel{6}{61}{\color{ink}$0$}
\artnode{42}{98}
\artlabel{37}{107}{\color{ink}$1$}
\artnode{103}{98}
\artlabel{109}{107}{\color{ink}$2$}
\artnode{132}{76}
\artlabel{142}{81}{\color{ink}$3$}
\artnode{132}{42}
\artlabel{137}{32}{\color{ink}$4$}
\artnode{90}{17}
\artlabel{90}{7}{\color{ink}$5$}
\artnode{37}{17}
\artlabel{31}{7}{\color{ink}$6$}
\artnode{190}{42}
\artlabel{199}{42}{\color{ink}$7$}
\artlabel{15}{93}{\color{jade}$A\,{:}\,5$}
\artlabel{72}{109}{\color{jade}$U\,{:}\,2$}
\artlabel{102}{77}{\color{jade}$C\,{:}\,3$}
\artlabel{154}{60}{\color{jade}$D\,{:}\,4$}
\artlabel{97}{38}{\color{jade}$W\,{:}\,2$}
\artlabel{64}{7}{\color{jade}$B\,{:}\,5$}
\artlabel{44}{47}{\color{jade}$V\,{:}\,2$}
\artlabel{171}{31}{\color{rust}$X\,{:}\,M$}
\artlabel{335}{62}{\begin{tabular}{@{}c@{\quad}ccccc@{}}\toprule
Centre & \multicolumn{5}{c@{}}{Repeat outwards}\\\cmidrule(l){2-6}
0 & 1 & 2 & 3 & 4 & 5\\
$\color{rust}ABCX$ & -- & $BD$ & $C$ & $D$ & $AC$\\\bottomrule
\multicolumn{6}{c}{\footnotesize $U,V,W$ omitted}
\end{tabular}}
\end{picture}\endgroup}

\newcommand{\nextvisit}[1]{\textcolor{jade}{\mathbf{#1}}}
\newcommand{\startdays}{%
\begingroup\small\setlength{\arraycolsep}{4.5pt}
$\begin{array}{l|*{9}{c}}
\text{Day}&t-1&t&t+1&t+2&t+3&t+4&t+5&t+6&t+7\\ \hline
X\text{ at }t,\ A\text{ at }t+3&&ACX&&\nextvisit{D}&\nextvisit{A}C&&&&\\
X\text{ at }t,\ A\text{ absent at }t+3&&ACX&&D&C&\nextvisit{D}&\nextvisit{A}C&&B\\
\text{Start at }t&D&AC&&BD&C&\nextvisit{D}&\nextvisit{A}C&&B
\end{array}$\endgroup}

\newcommand{\treediagram}{\begingroup\small\setlength{\unitlength}{1bp}%
\begin{picture}(450,105)
\artline{32 98 m 134 50 l 32 66 l S 32 34 m 134 50 l 32 2 l S
 134 50 m 322 50 l S 418 85 m 322 50 l 418 15 l S}
\artnode{134}{50}\artnode{228}{50}\artnode{322}{50}
\artnode{32}{98}\artnode{32}{66}\artnode{32}{34}\artnode{32}{2}
\artnode{418}{85}\artnode{418}{15}
\artlabel{142}{36}{\color{ink}$a$}
\artlabel{228}{36}{\color{ink}$p$}
\artlabel{314}{36}{\color{ink}$b$}
\artlabel{71}{91}{\color{jade}$A\,{:}\,6$}
\artlabel{61}{71}{\color{jade}$B\,{:}\,13$}
\artlabel{61}{29}{\color{jade}$C\,{:}\,19$}
\artlabel{71}{9}{\color{rust}$D\,{:}\,27$}
\artlabel{181}{61}{\color{jade}$G\,{:}\,2$}
\artlabel{275}{61}{\color{jade}$H\,{:}\,3$}
\artlabel{371}{79}{\color{jade}$E\,{:}\,3$}
\artlabel{371}{21}{\color{jade}$F\,{:}\,6$}
\end{picture}\endgroup}

\newcommand{\gapdiagram}{\begingroup\small\setlength{\unitlength}{1bp}%
\begin{picture}(450,58)
\artlabel{30}{45}{\color{jade}$5\times8$}
\artlabel{30}{13}{\color{rust}$8\times5$}
\artlabel{426}{45}{\color{jade}$\le 95$}
\artlabel{426}{13}{\color{rust}$\ge 96$}
\multiput(65,36)(64,0){5}{\color{jade!9!white}\rule{63bp}{18bp}}
\multiput(65,4)(40,0){8}{\color{rust!8!white}\rule{39bp}{18bp}}
\multiput(65,36)(64,0){6}{\color{jade}\rule{.65bp}{18bp}}
\multiput(65,4)(40,0){9}{\color{rust}\rule{.65bp}{18bp}}
\multiput(65,26)(8,0){41}{\color{ink!65!white}\rule{.55bp}{6bp}}
\multiput(97,45)(64,0){5}{\makebox(0,0){\color{jade}$\le 19$}}
\multiput(85,13)(40,0){8}{\makebox(0,0){\color{rust}$\ge 12$}}
\end{picture}\endgroup}

\newcommand{\ninediagram}{\begingroup\small\setlength{\unitlength}{1bp}%
\begin{picture}(450,145)
\artline{430 72 m 340 72 l S}
\artline{183 131 m 26 72 l S}
\artline{183 72 m 183 42 l S}
\artline{183 72 m 26 72 l S}
\artline{183 13 m 183 42 l S}
\artline{183 13 m 26 72 l S}
\artline{183 13 m 340 72 l S}
\artline{.65 .21 .10 RG [3 3] 0 d 183 131 m 340 72 l S}
\artline{.65 .21 .10 RG [3 3] 0 d 183 72 m 340 72 l S}
\artnode{430}{72}\artlabel{441}{72}{\color{ink}$0$}
\artnode{183}{131}\artlabel{183}{141}{\color{ink}$1$}
\artnode{183}{72}\artlabel{183}{83}{\color{ink}$2$}
\artnode{183}{13}\artlabel{183}{2}{\color{ink}$3$}
\artnode{183}{42}\artlabel{171}{42}{\color{ink}$4$}
\artnode{26}{72}\artlabel{15}{72}{\color{ink}$5$}
\artnode{340}{72}\artlabel{340}{61}{\color{ink}$6$}
\artlabel{386}{82}{\color{jade}$A\,{:}\,2$}
\artlabel{96}{111}{\color{jade}$B\,{:}\,4$}
\artlabel{204}{57}{\color{jade}$C\,{:}\,2$}
\artlabel{101}{82}{\color{jade}$D\,{:}\,4$}
\artlabel{204}{28}{\color{jade}$E\,{:}\,4$}
\artlabel{96}{32}{\color{jade}$F\,{:}\,3$}
\artlabel{268}{32}{\color{jade}$G\,{:}\,4$}
\artlabel{270}{111}{\color{rust}$R\,{:}\,M$}
\artlabel{263}{82}{\color{rust}$S\,{:}\,M$}
\end{picture}\endgroup}
\newcommand{\alphadays}{%
\begingroup\renewcommand{\arraystretch}{1.12}\setlength{\arraycolsep}{6pt}
$\begin{array}{l|*{7}{c}}
\text{Day}&0&1&2&3&4&5&6\\ \hline
B\text{ on day }2&DE&AG&\textcolor{jade}{\mathbf{BC}}&AG&CF&AD&AG\\
B\text{ on day }4&DE&AG&CF&AG&\textcolor{jade}{\mathbf{BC}}&AD&AG
\end{array}$\endgroup}
\newcommand{\betadays}{%
\begingroup\renewcommand{\arraystretch}{1.12}\setlength{\arraycolsep}{6pt}
$\begin{array}{l|*{9}{c}}
\text{Day}&0&1&2&3&4&5&6&7&8\\ \hline
G\text{ on day }3&BC&AD&CF&\textcolor{jade}{\mathbf{AG}}&DE&AC&CF&AD&BC\\
G\text{ on day }5&BC&AD&CF&AC&DE&\textcolor{jade}{\mathbf{AG}}&CF&AD&BC
\end{array}$\endgroup}

\newcommand{\boxdiagram}{\begingroup\small\color{ink}\setlength{\unitlength}{1bp}%
\begin{picture}(450,80)
\put(-275,0){\pathcalendar}
\artline{.78 .83 .85 RG .45 w 157 61 m 207 61 l 162 2 m 162 76 l S}
\artlabel{185}{70}{Max. gap}
\artlabel{185}{53}{$2$}
\artlabel{185}{38}{\color{jade}$4$}
\artlabel{185}{23}{\color{jade}$4$}
\artlabel{185}{8}{$2$}
\artline{.12 .29 .34 RG .85 w 218 39 m 252 39 l S 247 42 m 252 39 l 247 36 l S}
\artline{.92 .96 .96 rg 304 19 88 50 re f .58 .73 .74 RG .55 w 304 19 88 50 re S 304 44 m 392 44 l 348 19 m 348 69 l S}
\artlabel{269}{44}{$f_D$}
\artlabel{289}{19}{$4$}
\artlabel{289}{44}{$5$}
\artlabel{289}{69}{$6$}
\artlabel{304}{7}{$4$}
\artlabel{348}{7}{$5$}
\artlabel{392}{7}{$6$}
\artlabel{412}{7}{$f_B$}
\multiput(304,19)(44,0){3}{\multiput(0,0)(0,25){3}{\color{jade}\circle*{4.6}}}
\artlabel{316}{27}{$a$}
\artlabel{380}{61}{$h$}
\end{picture}\endgroup}

\usepackage{ifpdf}
\ifpdf\else

\newcommand{\showfigure}{\begin{figure}\centering}

\newcommand{\closefigure}{\end{figure}}

\renewenvironment{displayblock}[1]{%
  \def\closeblock{\csname close#1\endcsname}%
  \csname show#1\endcsname
}{\closeblock}
\renewcommand{\pathdiagram}{%
  \includegraphics[width=560pt,alt={Path p to t with deadlines 2, 4, 4, 2 and a dashed edge Z from q to s. The four columns show AD, BE, A and E.}]{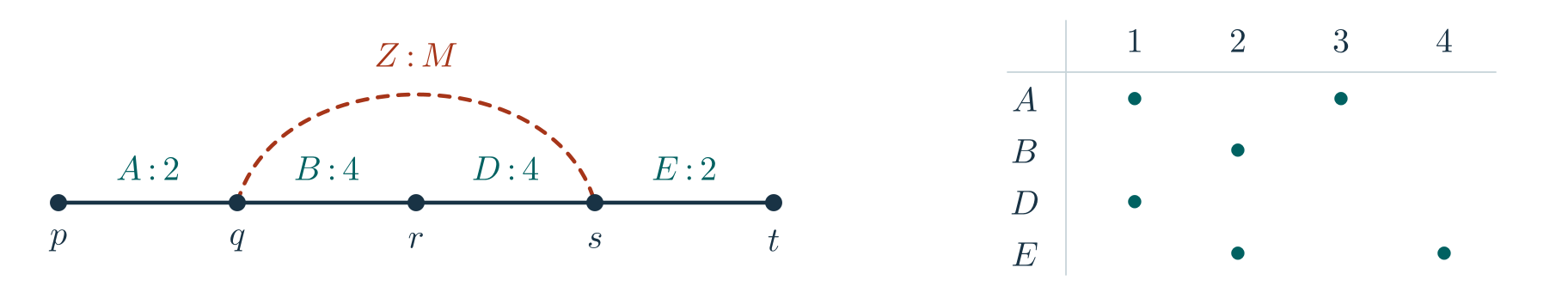}}
\renewcommand{\seconddiagram}{%
  \includegraphics[width=560pt,alt={Square with edges A, X, Z and Y and a leaf edge B at s. Z on day zero forces B and A on both neighbouring days. X is crossed out on days minus one, zero and one.}]{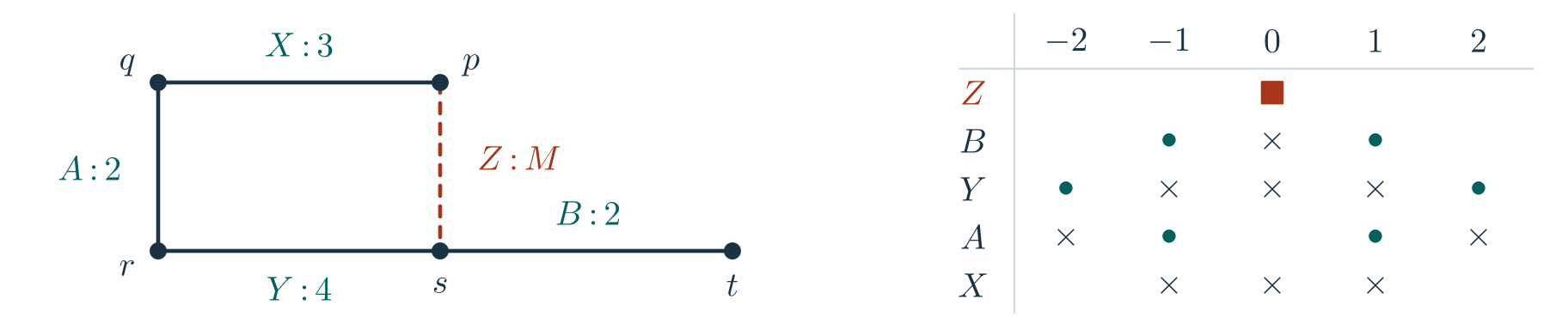}}
\renewcommand{\shortblocks}{%
  \includegraphics[width=560pt,alt={Three calendars aligned at day zero. The central matching is X for G1 and BX for G2 and G3. The rows extend four, three and nine days each way.}]{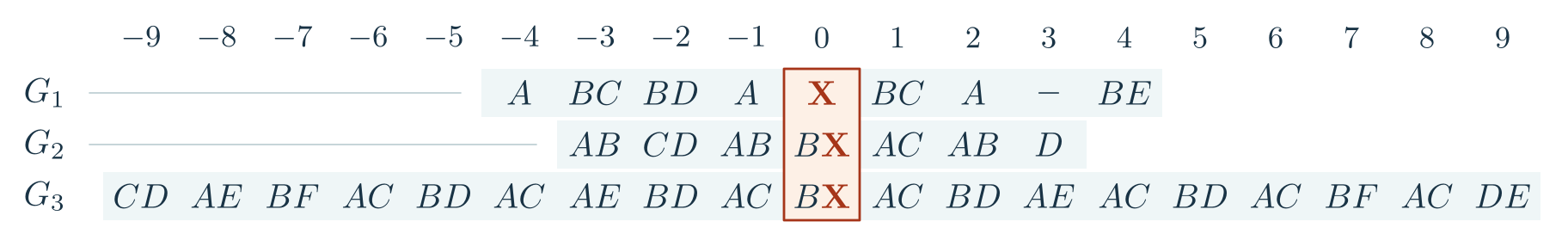}}
\renewcommand{\reflectedblocks}{%
  \includegraphics[width=560pt,alt={Symmetric calendars for alpha and beta. The nine central days meet every row. The central squares mark E for alpha and B for beta.}]{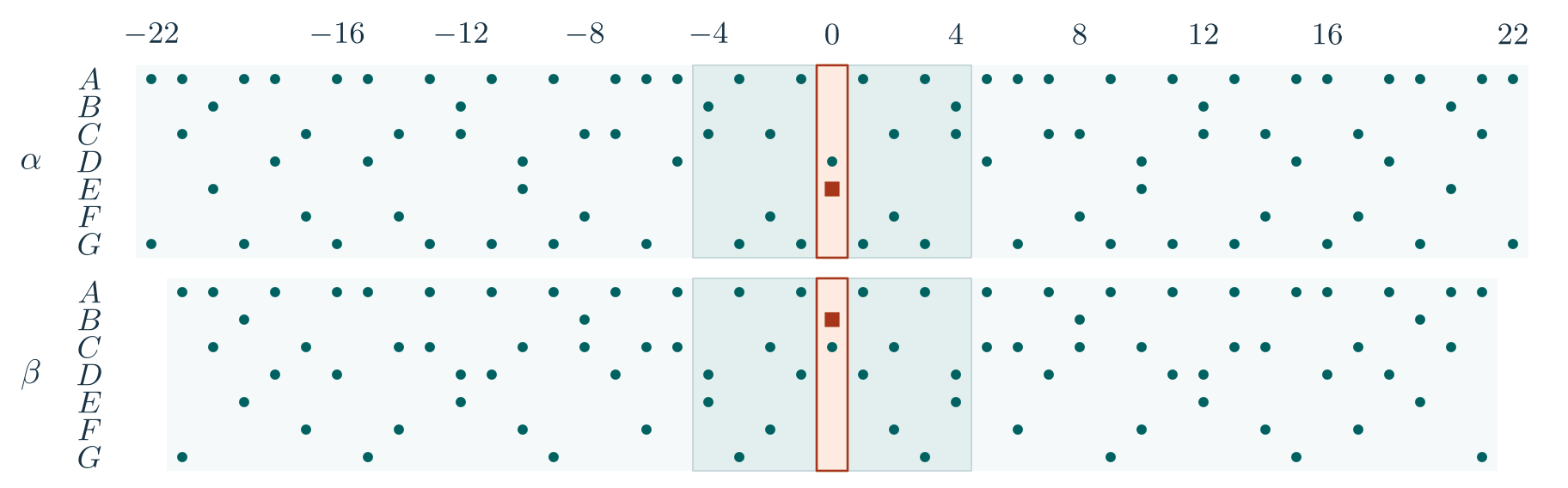}}
\renewcommand{\pairdiagram}{%
  \includegraphics[width=560pt,alt={Six-cycle p, a, A, q, B, b with chords X from a to B and Y from q to b. Two four-day calendars use one chord each on day three.}]{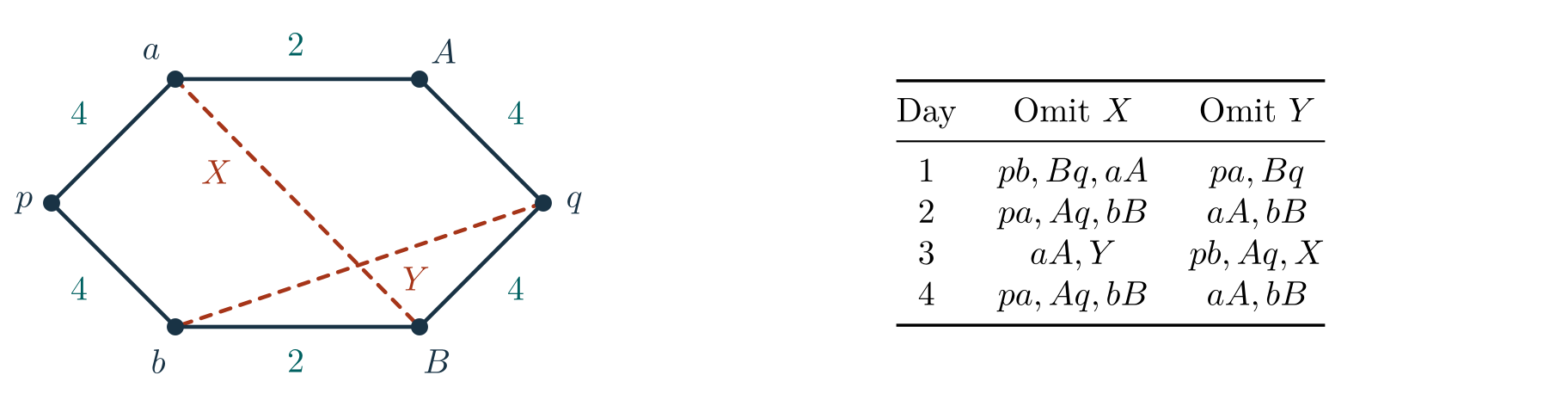}}
\renewcommand{\cyclediagram}{%
  \includegraphics[width=560pt,alt={From vertex 0 around the cycle the edges and deadlines are A 5, U 2, C 3, D 4, W 2, B 5, V 2. Edge X joins 4 to 7 with deadline M. Omitting U, V and W leaves ABCX at the centre, then an empty day, BD, C, D and AC.}]{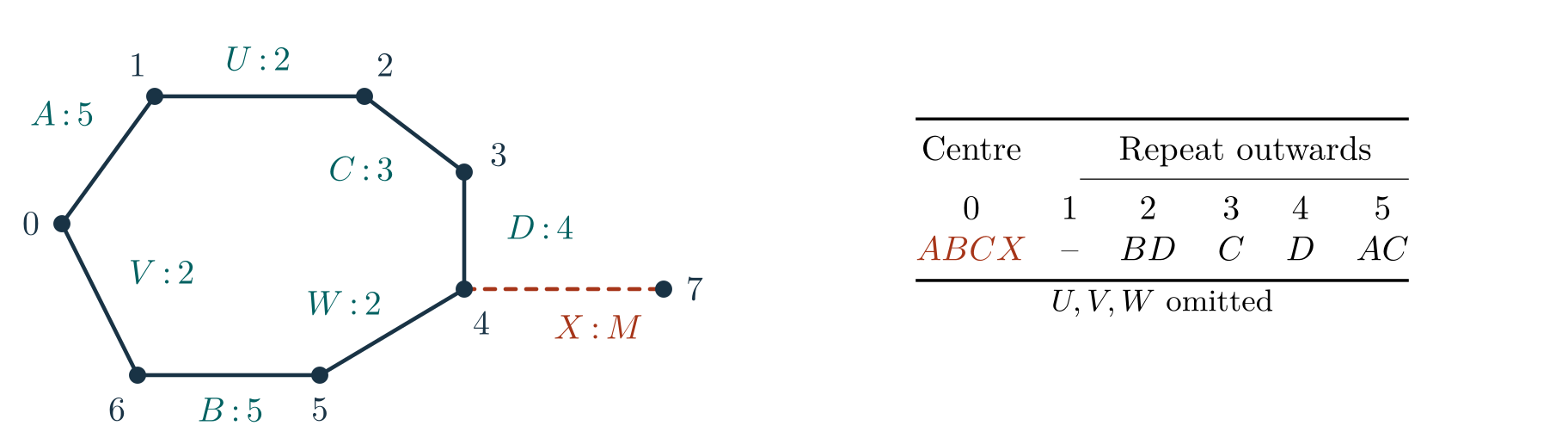}}
\renewcommand{\treediagram}{%
  \includegraphics[width=560pt,alt={Path a, p, b with deadlines 2 and 3. Leaf deadlines at a are 6, 13, 19 and 27. Leaf deadlines at b are 3 and 6.}]{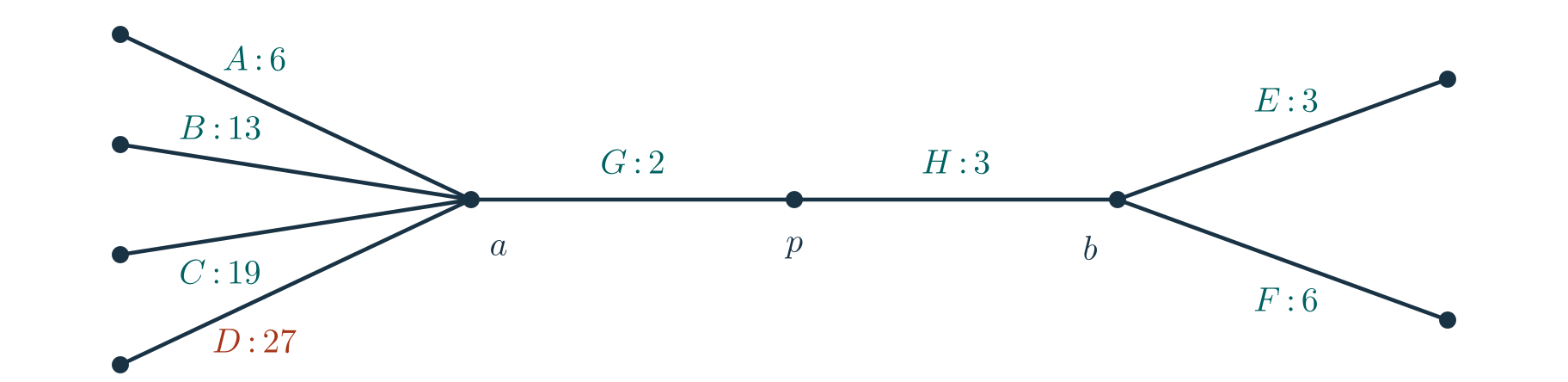}}
\renewcommand{\gapdiagram}{%
  \includegraphics[width=560pt,alt={Forty gaps partitioned into five groups of eight above and eight groups of five below. The upper total is at most 95 and the lower total at least 96.}]{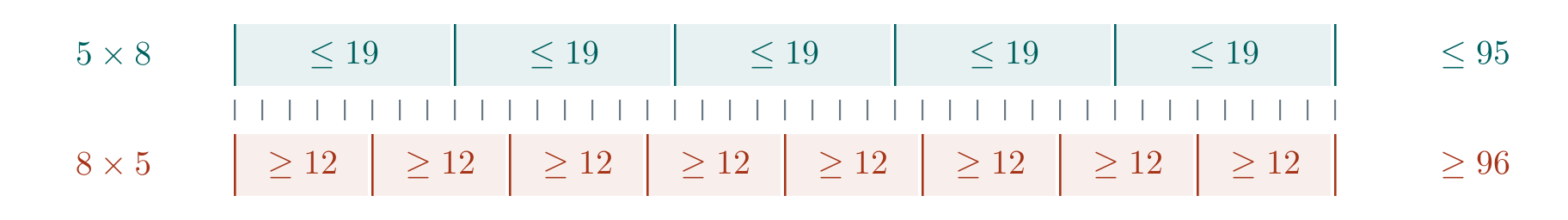}}
\renewcommand{\ninediagram}{%
  \includegraphics[width=560pt,alt={Dashed edges R from 1 to 6 and S from 2 to 6 meet A at 6. S meets C at 2. Edges A and C both have deadline two.}]{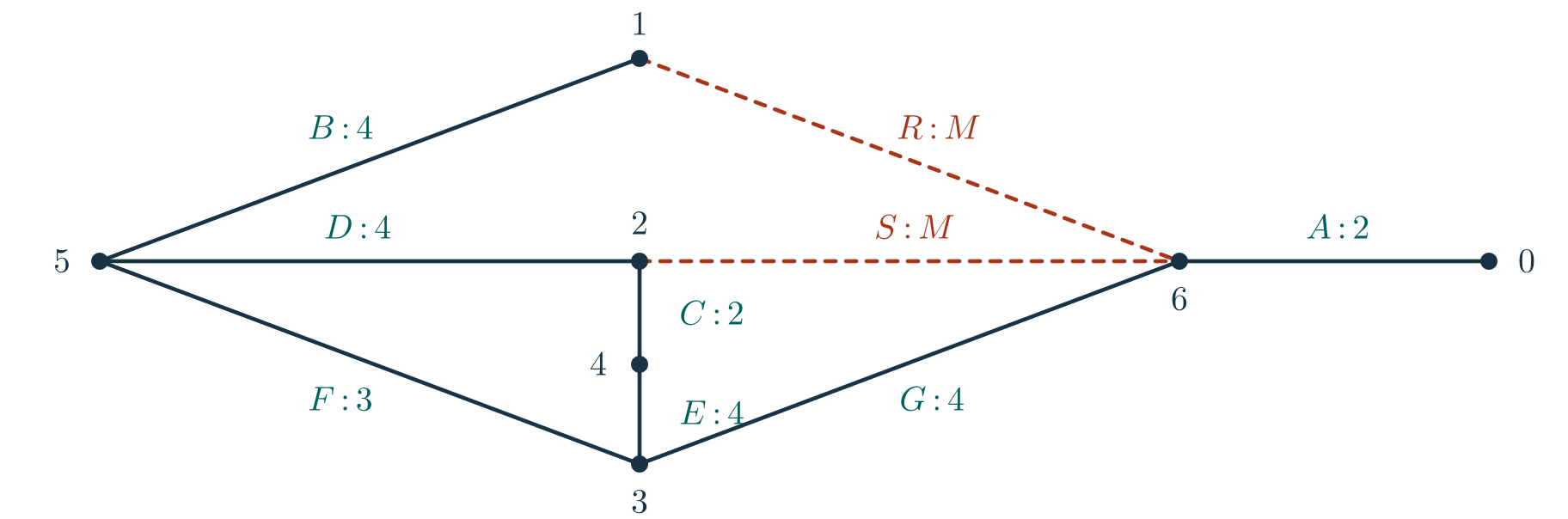}}
\renewcommand{\boxdiagram}{%
  \includegraphics[width=560pt,alt={Calendar AD, BE, A, E with maximum gaps 2, 4, 4, 2. A three by three grid shows deadlines for B and D from 4 to 6.}]{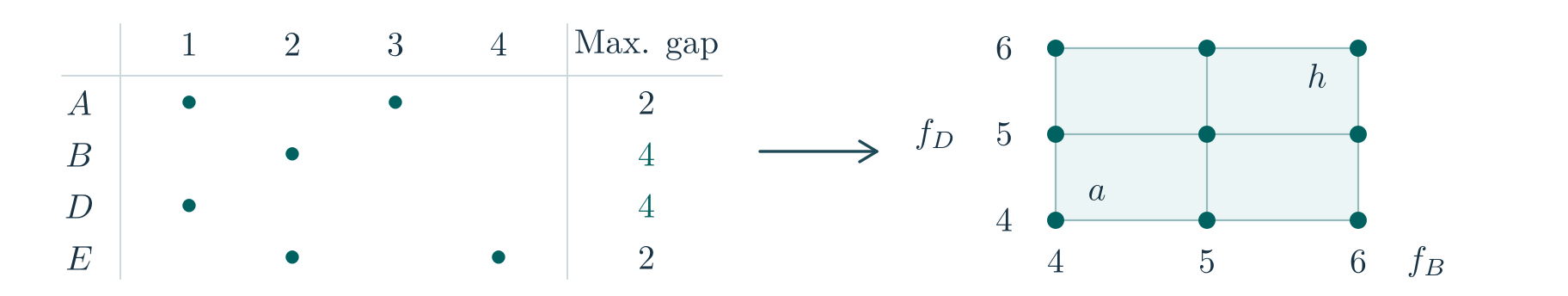}}
\renewcommand{\firstdiagram}{%
  \includegraphics[width=560pt,alt={Path p to t with a dashed chord Z from q to s. Increasing the deadline of D from four to five still leaves D excluded on all five days.}]{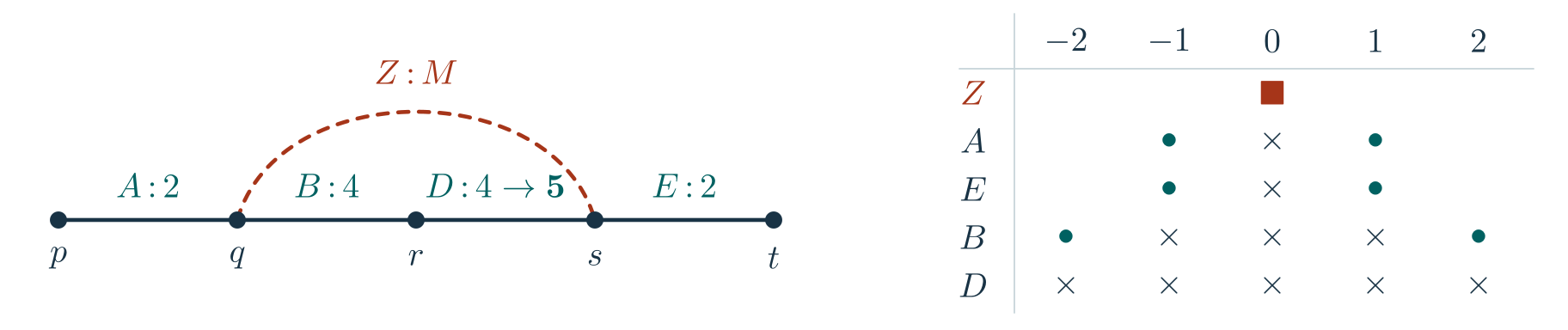}}
\renewcommand{\familydiagram}{%
  \includegraphics[width=560pt,alt={All four graphs contain the path 1, 2, 3, 4. In I, Z meets 1 and 4 and optionally 3. In II, III and IV, Z meets all four vertices. IV also joins 2 to 4.}]{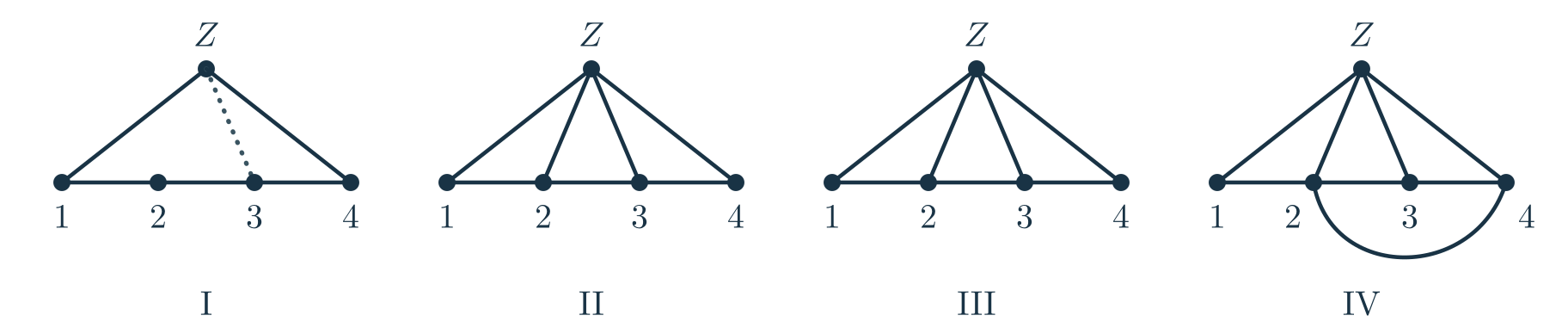}}
\fi

%% file: supplement.tex
\setcounter{section}{0}
\setcounter{equation}{0}
\setcounter{theorem}{0}
\setcounter{figure}{0}
\setcounter{table}{0}
\renewcommand{\theHsection}{supp.\arabic{section}}
\renewcommand{\theHequation}{supp.\arabic{equation}}
\renewcommand{\theHtheorem}{supp.\arabic{theorem}}
\renewcommand{\thefigure}{S\arabic{figure}}
\renewcommand{\thetable}{S\arabic{table}}
\bookmark[level=0,page=\thepage]{Supplement: Five edges and five days}
\null\vskip 2em
\begin{center}
  {\LARGE Five edges and five days\\[3pt]\large Supplement to \emph{Local feasibility in Polyamorous Scheduling}\par}
  \vskip 1.5em
  {\large\lineskip .5em\begin{tabular}[t]{c}Fabian Fetik\end{tabular}\par}
  \vskip 1em
  {\large 31 December 2026}
\end{center}
\par\vskip 1.5em

\begin{abstract}
We give a combinatorial classification of the infeasible instances with at most five edges and poly density at most $5/6$. In this range a single five-day test at any edge of largest deadline decides feasibility, with no assumption on the remaining graph. A feasible instance admits a schedule of period at most eight, except that a five-spoke star may require sixteen days. Both bounds are sharp. Appendices~E and~F prove the local obstructions in five examples from the article, each with six or seven edges.
\end{abstract}

\section{Schedules and density}
Each edge $e$ of a finite simple graph $G=(V,E)$ has a positive integer deadline $f_e$. A schedule is a sequence of matchings on days $0,1,\dots$ in which each edge $e$ occurs at least once in every $f_e$ consecutive days. A calendar is a finite list of matchings. Its periodic repetition is a schedule precisely when each edge occurs and has maximum cyclic gap at most its deadline. If an edge occurs only once, its cyclic gap is the length of the period.

A calendar is \emph{locally valid} if, for each edge $e$, every window of $f_e$ days within the calendar contains a visit to $e$. For positive odd $l$, the condition $C_e(l)$ means that some locally valid calendar of length $l$ has $e$ on its middle day. In a schedule any sufficiently late visit supplies such a centre.

For the set $\mathcal M$ of matchings and rates $r_e=1/f_e$, the \emph{poly density} is
\[
 d=\min\left\{\sum_{Q\in\mathcal M}w_Q :
      w_Q\ge0,\quad\sum_{Q\ni e}w_Q\ge r_e\quad(e\in E)\right\}.
\]
This is the matching-cover formulation in~\cite[Sections~6.1--6.2]{supp-fun}.
If every matching meets $S\subseteq E$ in at most $b$ edges, summing the cover constraints gives
\begin{equation}\label{supp-rank}
                 \sum_{e\in S}r_e\le b d .
\end{equation}
In particular the load $\ell(v)=\sum_{e\ni v}r_e$ at any vertex is at most $d$. For bipartite graphs equality holds at a vertex of maximum load. Indeed, if $N$ clears the denominators of the rates, replacing each edge $e$ by $Nr_e$ parallel copies gives a bipartite multigraph of maximum degree $N\max_v\ell(v)$. By K\H{o}nig's edge colouring theorem its edges partition into that many matchings, each of which receives weight $1/N$ in the cover.

\stephead{Local obstructions and periodic schedules.}
In the four families of Section~\ref{families}, a visit to the edge of largest deadline forces a contradiction within five days, as in the two examples of Section~\ref{base}. All other instances with at most five edges and $d\le5/6$ admit short periodic schedules. Appendix~A reduces the possible conflicts to a short list. Appendices~B and~C give the calendars and Appendix~D proves sharpness of the period bounds.

\newpage
\section{Two examples of the five-day test}\label{base}
In both examples $M\ge12$ and $u=1/M$. Mack's example consists of a path $p,q,r,s,t$ with successive edges $A,B,D,E$ of deadlines $2,4,4,2$ and an extra edge $Z=qs$ of deadline $M$. In Figures~\ref{fig:mack} and~\ref{fig:square}, a square marks the prescribed visit, a dot a forced visit and a cross an exclusion.

\begin{proposition}\label{first}
In this graph, the density is $3/4+u$ and $C_Z(5)$ fails. Both conclusions still hold if the deadline of $D$ increases from four to five.
\end{proposition}
\begin{displayblock}{figure}
\firstdiagram
\caption{Centring $Z$ rules out $D$ on all five days, whether its deadline is four or five.}\label{fig:mack}
\end{displayblock}
\begin{proof}
The load at $q$ is $3/4+u$. Weights $1/4,1/4,1/4,u$ on $AD,BE,AE,Z$ attain this bound for either deadline of $D$. Mack~\cite{supp-mack} gives a four-day contradiction for $f_D=4$ and reports infeasibility for $f_D=5$ at $M=100$. The same five-day argument applies to both cases.

Since $Z$ excludes $A$ and $E$ on day zero, both occur on days $-1$ and $1$. Thus $B$ is absent on days $-1,0,1$. Its four-day windows $[-2,1]$ and $[-1,2]$ force it on days $-2$ and $2$, respectively. The occurrences of $B,E,Z,E,B$ on these five days exclude $D$ throughout.
\end{proof}

\begin{proposition}\label{supp-second}
Let $X=pq,A=qr,Y=rs,Z=sp$ form a cycle and let $B=st$ be a pendant edge. If $X,A,Y,Z,B$ have deadlines $3,2,4,M,2$, respectively, then the instance is bipartite, has density $5/6$ and fails $C_Z(5)$.
\end{proposition}
\begin{displayblock}{figure}
\seconddiagram
\caption{The visits to $A$ on days $-1$ and $1$, together with $Z$ on day zero, exclude $X$ for three days.}\label{fig:square}
\end{displayblock}
\begin{proof}
The graph has bipartition $\{p,r,t\},\{q,s\}$. Since $X$ and $A$ meet at $q$, their rates give $d\ge5/6$. The matchings $AZ,AB,XB,XY$ attain this bound with weights $u,1/2-u,u,1/3-u$, respectively. These weights cover $Y$ because $1/3-u\ge1/4$ and meet the other four rates exactly.

The occurrence of $Z$ forces $B$ on days $-1$ and $1$, excluding $Y$ throughout $[-1,1]$. Thus $Y$ must occur on days $-2$ and $2$. Since $A$ meets $Y$ and has deadline two, it must occur on days $-1$ and $1$. Together with $Z$ it excludes $X$ for three consecutive days.
\end{proof}

In both graphs a schedule would require arbitrarily late visits to $Z$, so the five-day contradiction proves infeasibility. In the bipartite example the three-day block $XB,AZ,XB$ centres $Z$. Alternating $XY$ and $AB$ supplies the other three-day centres and gives a schedule after deleting $Z$. Thus even a three-day test at every edge fails to detect this obstruction.

\newpage
\section{Classification of infeasible instances}\label{families}
The \emph{conflict graph} $H=L(G)$ has the edges of $G$ as vertices, called tasks. Tasks conflict if their edges meet. Matchings in $G$ are independent sets in $H$. By~\eqref{supp-rank}, each clique has total rate at most $d$.

The path $1,2,3,4$ in \figref{families} represents $X,A,Y,B$ in family~I (Proposition~\ref{supp-second}) and $A,B,D,E$ in family~II (Proposition~\ref{first}). The deadline of $Z$ is $M$.

\begin{theorem}\label{classification}
Suppose $|E|\le5$ and $d\le5/6$. An instance is infeasible if and only if its conflict graph and deadlines belong, up to relabelling, to one of the families I--IV in \figref{families} and \tabref{families}. Every feasible instance admits a schedule of period at most 16, and one of period at most eight unless the edges form a five-spoke star.
\end{theorem}
\begin{displayblock}{figure}
\familydiagram
\caption{The dotted edge in I is optional. II and III have the same edges. Only IV has the chord $2$--$4$.}\label{fig:families}
\end{displayblock}

\begin{displayblock}{table}
\begin{tabular}{@{}cllll@{}}\toprule
Case & Deadlines in path order & Neighbours of $Z$ & Range & Density\\\midrule
I & $3,2,4,2$ & $\{1,4\}$ or $\{1,3,4\}$ & $M\ge12$ & $5/6$\\
II & $2,4,4,2$ or $2,4,5,2$ & all & $M\ge12$ & $3/4+1/M$\\
III & $2,4,3,3$ & all & $M\ge12$ & $3/4+1/M$\\
IV & $2,4,3,5$ & all & $M\ge20$ & $47/60+1/M$\\\bottomrule
\end{tabular}
\caption{The bound $d\le5/6$ holds exactly for $M\ge12$ in families I--III and for $M\ge20$ in IV.}\label{tab:families}
\end{displayblock}

At $M=12$ both forms of I, case II with two fours and case III fall within Mack's five-vertex search~\cite{supp-mack}. In each family, a central visit to $Z$ forces a violation within five days.

\stephead{Proof of the exclusions.}
Family~I with the conflict $ZY$ is Proposition~\ref{supp-second}. Removing this conflict preserves the cover and the lower bound from $A,X$. If $Y$ is absent on day zero, the same proof applies. Otherwise $Y$ forces $A$ on both adjacent days, again excluding $X$ for three days. Since at most two tasks fit in a matching, $1/3+1/2+1/4+1/2+1/M\le 2(5/6)$, so $M\ge12$. Case II is Proposition~\ref{first}.

In III and IV, task 1 is forced on days $\pm1$, hence task 2 on days $\pm2$. Task 3 misses days $-2,0,2$, so its windows $[-2,0]$ and $[0,2]$ force it on days $-1,1$. Together with $Z$ it excludes task 4 for three days in III. In IV the chord extends the exclusion to both outer days.

Here $13$ denotes the pair of tasks 1 and 3, and similarly for the other pairs. In III the cover assigning weights $1/3,1/6,1/4,1/M$ to $13,14,24,Z$ attains the lower bound from the clique $1,2,Z$. In IV the corresponding clique is $2,3,4,Z$, and the cover assigns weights $1/4,1/3,1/5,1/M$ to $2,13,14,Z$. In II--IV the restriction $d\le5/6$ now gives precisely the ranges of $M$ in \tabref{families}.

A five-cycle realises I without the optional conflict, and Proposition~\ref{first} gives the graph for III. In IV the edges $2,3,4,Z$ form a star and edge 1 joins the tips of $2,Z$.

Appendices~A--C construct the claimed schedules outside these families.

\begin{corollary}\label{c5}
If $1\le |E|\le5$ and $d\le5/6$, then for any edge $z$ of largest deadline the instance is feasible if and only if $C_z(5)$ holds.
\end{corollary}
\begin{proof}
A schedule supplies the required centre. In each infeasible family $Z$ is the unique edge of largest deadline and a central visit to $Z$ gives a contradiction within five days.
\end{proof}
\newpage\appendix
\section{Reduction to connected conflict graphs on five tasks}
Repeating a calendar gives a schedule if every task occurs and its largest cyclic gap meets its deadline. Tables~\ref{tab:four}--\ref{tab:five} list the gaps in alphabetical order. For example, repeating \texttt{ABAC} gives gaps $(2,4,4)$ and so meets deadlines $(2,5,7)$ as well. In \texttt{C AD BE} spaces separate days.

Throughout Appendices A--C, $d\le5/6$. The clique bound gives every task a deadline of at least two. No two adjacent tasks can both have deadline two. If one task in a triangle has deadline two, the other two have deadlines at least four.

\textbf{At most four tasks.} A triangle-free graph on at most four vertices is bipartite, so its two parts can alternate. A triangle admits \texttt{ABC} if all deadlines are at least three, and \texttt{ABAC} if $A$ has deadline two. A fourth task with at most one neighbour can occur whenever no neighbour occurs. If it has two neighbours, merging it with the remaining triangle task under the smaller deadline gives a triangle schedule serving the two merged tasks together.

For a four-clique with tasks $A,B,C,D$ in order of deadlines $a\le b\le c\le h$, the first applicable row of \tabref{four} gives a schedule.

\begin{displayblock}{table}
\small
\begin{tabular}{@{}lll@{}}\toprule
Condition & Maximum gaps & Calendar\\ \midrule
$a\ge4$ & \calendar{4,4,4,4}{ABCD}\\
$a=2,\ b\ge6$ & \calendar{2,6,6,6}{ABACAD}\\
$a=2,\ b\le5$ & \calendar{2,4,8,8}{ABACABAD}\\
$a=b=3$ & \calendar{3,3,6,6}{ABCABD}\\
$a=3,\ b=4,\ c=5$ & \calendar{3,4,5,8}{ABDACBAC}\\
$a=3,\ b=4,\ c\ge6$ & \calendar{3,4,6,6}{ABCADB}\\
$a=3,\ b\ge5$ & \calendar{3,5,5,5}{ABACD}\\
\bottomrule\end{tabular}
\caption{Each period has at most eight days. In every row at least three distinct tasks occur in any four consecutive days, even across a period boundary.}\label{tab:four}
\end{displayblock}
If $a=2$, then $1/b+1/c+1/h\le1/3$, so $b\ge4$ and $b\le5$ implies $c\ge8$. If $a=b=3$, then $1/c+1/h\le1/6$. For $a=3,b=4$ the same sum is at most $1/4$, giving $c\ge5$ and $h\ge20$ when $c=5$.

\textbf{Disconnected graphs and leaves.} An isolated task can run every day, so the eight-day bound still applies. Without isolated tasks, a disconnected five-task graph has components of sizes two and three. The pair can alternate. The other three admit a schedule of period two, three or four. Thus a common period of at most six suffices.

Deleting a leaf $L$ from a connected five-task graph gives a connected graph on four tasks. If $T$, the neighbour of $L$, never occurs on consecutive days, $L$ can occur on every day without $T$. Only one case needs special care. In the four-task graph, $T$ is itself a leaf attached to a triangle. In \texttt{ABAC} its neighbour on the triangle occurs only on days of one parity, so $T$ can use the other parity. In \texttt{ABC} two days per period are available to $T$. One suffices if its deadline is at least three. Otherwise $T$ needs both, but then $L$ has deadline at least three and can take the remaining day.

\textbf{Reduction.} The remaining conflict graphs $H$ are connected on five tasks with minimum degree at least two. Ignoring isolated vertices of $G$, maximum degree two or five in $G$ gives a five-cycle or a star, respectively. For maximum degree four the fifth edge joins two spoke tips, so its task meets exactly two members of a four-clique.

For maximum degree three, let $ox,oy,oz$ be the three spokes at a vertex $o$. Each remaining edge must meet a spoke tip, or it would have at most one conflict. An \emph{inner} edge joins two tips. Two inner edges give $H$ isomorphic to $K_5$ minus two disjoint edges. Merging each nonadjacent pair with the smaller deadline reduces this case to a triangle. With one inner edge the other edge must meet one of its endpoints. For extra edges $xy,xw$, the tasks $xw,xy,oy,oz$ form a path and $ox$ is universal. With no inner edges the two extra edges must meet. A shared tip gives two triangles with a common task, whereas a shared outside endpoint gives a five-cycle with one chord.

Appendix~B covers the remaining cases with a compatible pair and Appendix~C the star.

\newpage
\section{Five tasks with a compatible pair}

The deadlines of $A,B,C,D,E$ are denoted by $a,b,c,h,e$, respectively, with $d$ reserved for density. A task of deadline two leaves at most $1/3$ for the sum of the other rates in each clique containing it. Its position often determines which calendar applies.

\subsection{\texorpdfstring{Two triangles $ABC$ and $CDE$}{Two triangles}}

\begin{displayblock}{table}
\small
\begin{tabular}{@{}lll@{}}\toprule
Row & Maximum gaps & Calendar\\ \midrule
1 & \calendar{3,3,3,3,3}{C AD BE}\\
2 & \calendar{4,4,2,4,4}{C AD C BE}\\
3 & \calendar{2,4,4,2,4}{C AD BE AD}\\
4 & \calendar{2,4,4,3,3}{C AD BE AD C AE BD AE}\\
\bottomrule\end{tabular}
\caption{The shared task $C$ occurs alone. Each other day pairs one of $A,B$ with one of $D,E$.}\label{tab:triangles}
\end{displayblock}
When all deadlines are at least three, the first row of \tabref{triangles} gives $C$, $AD$ and $BE$ one day each. If $c=2$, a second visit to $C$ separates the two pairs. The two triangle bounds give $a,b,h,e\ge4$, as required by row~2.

Otherwise, by symmetry, $A$ has deadline two and $b,c\ge4$. If a second task has deadline two it can only be $D$ or $E$, say $D$. This forces $e\ge4$ and gives row~3. With only $A$ at deadline two, $h,e\ge3$ and row~4 applies.

\subsection{\texorpdfstring{The cycle $A,B,D,E,C,A$ with or without the chord $CD$}{Cycle with optional chord}}

\begin{displayblock}{table}
\small
\begin{tabular}{@{}lll@{}}\toprule
Row & Maximum gaps & Calendar\\ \midrule
1 & \calendar{2,2,2,4,4}{BC AD BC AE}\\
2 & \calendar{2,3,3,3,3}{BC AD AE}\\
3 & \calendar{3,3,4,4,2}{BC AE AD BE}\\
4 & \calendar{2,4,4,4,2}{BC AE AD AE}\\
5 & \calendar{2,3,5,5,2}{BC AE AD BE AE}\\
6 & \calendar{2,3,6,4,2}{BC AE AD BE AD AE}\\
7 & \calendar{2,4,2,4,2}{AE CD AE BC}\\
\bottomrule\end{tabular}
\caption{Only row 7 pairs $C$ with $D$. The other six calendars work with or without the chord $CD$.}\label{tab:cycle}
\end{displayblock}
Row~2 of \tabref{cycle} works whenever all five deadlines are at least three. If the cycle has no chord and just one task has deadline two, a rotation of the cycle puts that task at $A$, so the same row applies.

With the chord present, reflection interchanges $A$ with $B$ and $C$ with $D$. Thus if either $C$ or $D$ has deadline two, it suffices to treat $c=2$. The triangle $CDE$ gives $h,e\ge4$, so row~1 applies even if $b=2$. If only $E$ has deadline two, then $c,h\ge4$ and row~3 applies. If $A$ or $B$ alone has deadline two, row~2 applies up to reflection.

At most two tasks can have deadline two, since they form an independent set. All nonadjacent pairs on the chordless cycle are equivalent by symmetry. With the chord, reflection interchanges the remaining pairs $A,E$ and $B,E$. Thus $a=e=2$ represents all remaining cases. The subset bound on all five tasks gives
\[1/b+1/c+1/h\le 2/3.\]
If $c=3$, the chord is impossible and $b,h\ge4$, so row~7 applies. Suppose $c\ge4$. Row~4 covers $b,h\ge4$. If either $b$ or $h$ is three, we may assume $b=3$. On the chordless cycle a reflection fixing $C$ interchanges $B$ and $D$. With the chord, $e=2$ forces $h\ge4$ in the triangle $CDE$. We then have $1/c+1/h\le1/3$. Row~5 covers $c,h\ge5$, while $h=4$ forces $c\ge12$ and gives row~6. The remaining possibility $c=4$ forces $h\ge12$, which is \textbf{case~I} with path $B,A,C,E$ and $Z=D$.

\newpage
\subsection{\texorpdfstring{Path $A,B,D,E$ with universal task $C$}{Path with universal task}}

\begin{displayblock}{table}
\small
\begin{tabular}{@{}lll@{}}\toprule
Row & Maximum gaps & Calendar\\ \midrule
1 & \calendar{3,3,3,3,3}{C AD BE}\\
2 & \calendar{4,4,2,4,4}{C AD C BE}\\
3 & \calendar{2,4,4,2,4}{C AD BE AD}\\
4 & \calendar{2,4,4,4,3}{C AD BE AE}\\
5 & \calendar{2,5,5,3,3}{C AD BE AD AE}\\
6 & \calendar{2,8,4,3,3}{C AD BE AD C AE AD AE}\\
7 & \calendar{2,4,6,6,2}{C AE BE AD BE AE}\\
8 & \calendar{2,5,5,5,2}{C AE AD BE AE}\\
9 & \calendar{2,8,4,8,2}{C AE AD AE C AE BE AE}\\
\bottomrule\end{tabular}
\caption{The universal task $C$ occurs alone. Each other day pairs two tasks of the path.}\label{tab:universal}
\end{displayblock}
Row~1 of \tabref{universal} applies when all deadlines are at least three. If $c=2$, the triangles containing $C$ force all four other deadlines to be at least four, so row~2 applies. The two interior tasks of the path are symmetric. If one has deadline two, say $D$, the triangles through $D$ give $b,c,e\ge4$, so row~3 applies even if $a=2$.

Suppose only one endpoint has deadline two, say $A$, and all other deadlines are larger. The triangle $ABC$ gives $1/b+1/c\le1/3$. Rows~3 and~4 cover $e\ge4$ and $h\ge4$, respectively. When $h=e=3$, row~5 covers $b,c\ge5$ and row~6 covers $c=4$, which forces $b\ge12$. This leaves $b=4$ and $c\ge12$, precisely \textbf{case~III}.

If $a=e=2$, we may assume $b\le h$ by reflection. The two end triangles give $1/b+1/c\le1/3$ and $1/h+1/c\le1/3$. For $c=4$ these imply $b,h\ge12$, giving row~9. Row~8 covers $b,c\ge5$. Otherwise $b=4$ and $c\ge12$, so row~7 applies for $h\ge6$. The remaining values $h=4,5$ give \textbf{case~II}. In both II and III the task $C$ plays the role of $Z$.

\subsection{\texorpdfstring{Four-clique $BCDE$ and task $A$ adjacent only to $B,C$}{Four-clique and a fifth task}}

On days used by the clique, $A$ can occur only with $D$ or $E$. By symmetry $b\le c$ and $h\le e$. Ordering the four clique tasks by deadline gives a calendar from \tabref{four}. If $a\ge h$, $A$ can accompany every visit to $D$. If $a\ge4$, it suffices to add $A$ to every visit to $D$ or $E$. Indeed, at least three distinct clique tasks occur in any four consecutive days, so at least one of $D,E$ occurs.

For $a=3<h$, the triangle $ABC$ gives $b\ge3$. Row~1 of \tabref{clique} covers $b\ge4$. If $b=3$, then $c\ge6$, so row~5 applies for $h\ge5$. For $h=4$ the clique gives $1/c+1/e\le1/4$, forcing $e\ge5$. Row~6 covers $e\ge6$, while $e=5$ forces $c\ge20$ and gives row~7.

The remaining case is $a=2<h$. Again $1/b+1/c\le1/3$, so $b,c\ge4$.

\begin{displayblock}{table}
\small
\begin{tabular}{@{}lll@{}}\toprule
Row & Maximum gaps & Calendar\\ \midrule
1 & \calendar{2,4,4,4,4}{B AD C AE}\\
2 & \calendar{2,4,8,3,6}{B AD C AD B AE AD AE}\\
3 & \calendar{2,5,8,3,4}{B AD C AE AD B AD AE}\\
4 & \calendar{2,6,6,3,3}{B AD AE C AD AE}\\
5 & \calendar{3,3,5,5,5}{B AD B C AE}\\
6 & \calendar{3,3,6,4,6}{B AD C B AE AD}\\
7 & \calendar{3,3,8,4,5}{B AD C B AE AD B AE}\\
\bottomrule\end{tabular}
\caption{Every visit to $A$ coincides with $D$ or $E$. The largest gap for $A$ is two days in rows 1--4 and three days in rows 5--7.}\label{tab:clique}
\end{displayblock}
If $h\ge4$, row~1 alternates visits to $A$ with visits to its neighbours. For $h=3$ the clique gives $1/b+1/c+1/e\le1/2$. If $b=4$, the triangle bound gives $c\ge12$ and the clique bound gives $e\ge5$. Row~2 covers $e\ge6$, but $e=5$ forces $c\ge20$, giving \textbf{case~IV} with path $A,B,D,E$ and $Z=C$. For $b=5$, $c\ge8$ and $e\ge4$ give row~3. Row~4 covers $b\ge6$.

\newpage\section{Five spokes}

When $H$ is complete, at most one task can occur each day. G\k{a}sieniec, Smith and Wild~\cite[Table~1]{supp-pin} give all fourteen calendars in \tabref{five}, up to cyclic shifts, reversal and permutations of tasks with equal bounds. Their table also includes the four-task pattern $(3,4,5,8)$ of Appendix~A. It remains to show that for every admissible deadline vector, some row of \tabref{five} meets all five deadlines.

For $a\le b\le c\le h\le e$, the clique bound gives $1/a+1/b+1/c+1/h+1/e\le5/6$.

\begin{displayblock}{table}
\small
\begin{tabular}{@{}lll@{}}\toprule
Row & Maximum gaps & Calendar\\ \midrule
1 & \calendar{2,4,8,16,16}{ABACABADABACABAE}\\
2 & \calendar{2,6,6,12,12}{ABACADABACAE}\\
3 & \calendar{2,6,8,10,16}{ABADABACADABAEAC}\\
4 & \calendar{2,8,8,8,8}{ABACADAE}\\
5 & \calendar{3,3,6,12,12}{ABCABDABCABE}\\
6 & \calendar{3,4,5,14,14}{ACABDACBABCAEB}\\
7 & \calendar{3,4,6,10,16}{ACABDACBAEABCADB}\\
8 & \calendar{3,4,8,8,8}{ACABDAEB}\\
9 & \calendar{3,5,5,9,9}{ABCADBACE}\\
10 & \calendar{3,5,6,7,12}{ABDABCADBAEC}\\
11 & \calendar{4,4,4,8,8}{ABCDABCE}\\
12 & \calendar{4,4,6,6,6}{ACBDAEBCADBE}\\
13 & \calendar{4,5,5,6,10}{ADABCDAEBC}\\
14 & \calendar{5,5,5,5,5}{ABCDE}\\
\bottomrule\end{tabular}
\caption{Five-spoke star calendars of period at most sixteen for the gap vectors in~\cite[Table~1]{supp-pin}.}\label{tab:five}
\end{displayblock}
\stephead{Shortest deadline two.}
Here $b\ge4$. If $b\le5$, the last three rates sum to at most $2/15$, forcing $c\ge8$ and $h\ge16$ (row~1). When $b=6$ we have $h>12$, so row~2 applies. The same row covers $b=7$ and $h\ge12$. If $b=7$ and $h\le11$, then $1/c+1/h<4/21$ forces $c=h=11$, leaving $e\ge16$ (row~3). Row~4 covers $b\ge8$.

\stephead{Shortest deadline three.}
For $a=b=3$ we have $c>6$ and $h>12$ (row~5). If $a=3$ and $b=4$, the last three rates sum to at most $1/4$. Thus $c\ge5$, with $h>20$ when $c=5$ (row~6). For $c\in\{6,7\}$ we have $h\ge10$. Row~5 applies again if $h\ge12$. A smaller $h$ leaves so little capacity for $E$ that $1/e\le1/4-1/7-1/11<1/16$, giving row~7. Row~8 covers $c\ge8$.

When $a=3$ and $b\ge5$, row~8 covers $c\ge8$ and row~9 covers $h\ge9$. Otherwise $7\le h\le8$ since $h\le6$ would imply $1/b+1/c+1/h\ge1/2$, leaving no positive rate for $E$. Here $c=5$ would give $1/b+1/c+1/h\ge2/5+1/8>1/2$. Thus $6\le c\le7$ and $1/e\le1/2-2/7-1/8<1/11$, giving row 10.

\stephead{Shortest deadline at least four.}
For $a=4$, rows~11 and~12 cover $h\ge8$ and $c\ge6$, respectively. Otherwise $c\le5$ and $h\le7$. If $b=4$, then $1/c+1/h\ge1/5+1/7>1/3$, contradicting the clique bound. Hence $b=c=5$, so $1/h+1/e\le11/60$. This gives $h\ge6$ and $1/e\le11/60-1/7<1/10$ (row~13). Finally, row~14 covers $a\ge5$.

Every schedule constructed in Appendices A and B has period at most eight. Five pairwise incident edges in a simple graph share a vertex, so only a five-spoke star can require a longer period. This completes the proof of Theorem~\ref{classification}.
\newpage
\section{Sharp period bounds and minimal obstructions}
\begin{proposition}
Both period bounds in Theorem~\ref{classification} are sharp, even on connected bipartite graphs.
\end{proposition}
\begin{proof}
The five-spoke star with deadlines $(2,5,8,240,240)$ on $A,B,C,D,E$ has density $5/6$. Indeed, a matching contains at most one spoke, so the density equals the sum of the five rates.

The second graph has four spokes $A,B,C,D$ of deadlines $(2,4,24,24)$ and an edge $E$ of deadline 24 attached at the tip of $C$. The spokes alone have density $5/6$. Pairing $E$ with $D$ in their fractional cover preserves this value.

Repeating the rows of \tabref{periods} gives schedules of periods 16 and eight, respectively.
\begin{displayblock}{table}
$\begin{array}{@{}*{16}{c}@{}}
A&B&A&C&A&B&A&D&A&B&A&C&A&B&A&E\\
A&B&A&C&A&B&A&DE
\end{array}$
\caption{On the five-spoke star $D$ and $E$ require separate days. In the second graph they share the eighth day, completing the shorter period.}\label{tab:periods}
\end{displayblock}

The deadlines of $A$ and $B$ limit how often the other spokes can occur. In a schedule of period $t$, a day is \emph{marked} if it serves a spoke other than $A$ or $B$. In the second graph $E$ is not a spoke. Two marked days cannot be consecutive, since $A$ has deadline two. If they were two or three days apart, $A$ would have to occur immediately before and after each of them. This would exclude $B$ from the day before the first marked day through the day after the second, a run of at least five days. Yet $B$ has deadline five in the first graph and four in the second.

Marked days are therefore at least four days apart, including across period boundaries. Their cyclic gaps sum to $t$, so there are at most $t/4$ marked days per period. In the first example $C$ occurs at least $t/8$ times per period, and $D$ and $E$ each require a further day. In the second example $C$ and $D$ require distinct days. Thus the respective bounds are
\[
  \frac{t}{4}\ge \frac{t}{8}+2 \quad\Longrightarrow\quad t\ge16,
  \qquad
  \frac{t}{4}\ge 2 \quad\Longrightarrow\quad t\ge8. \qedhere
\]
\end{proof}

\begin{remark}
The small star cases were settled earlier~\cite{supp-ding,supp-pin}. The lower bounds also follow from~\cite[Table~1 and Section~7]{supp-pin}. A shorter period would yield a schedule for $(2,5,8,15,15)$ or, on the four spokes, $(2,4,7,7)$, since no cyclic gap exceeds the period. In each case every gap vector of the corresponding size in their Table~1 exceeds at least one deadline.
\end{remark}

\stephead{Density and size.}
By Theorem~\ref{classification}, at $d\le5/6$ every infeasible instance with at most five edges has exactly five and satisfies $d>3/4$. The densities in Proposition~\ref{first} approach $3/4$ as $M$ grows. Both examples of Section~\ref{base} also minimise the number of vertices. Indeed, any graph on at most four vertices embeds in $K_4$, whose edges fall into three pairs of opposite edges. An edge of shortest deadline from each nonempty group gives at most three pairwise incident tasks of total rate at most $d$. In their schedule from Appendix~A, each visit can serve the entire group.

In a bipartite graph the conflict neighbours of each edge split into two cliques, one per endpoint, with no cross edges. This excludes II--IV, where the neighbourhood of $Z$ is connected but incomplete. In I a chordless five-cycle of conflicts forces a five-cycle in $G$, as successive conflicts use opposite ends. With the optional conflict, $Y,B,Z$ are three spokes, and $A,X$ attach to the tips of $Y,Z$ and meet at a new vertex. Thus the square with one leaf is the only bipartite obstruction up to isolated vertices and the choice of $M$. Its density is exactly $5/6$.

\newpage
\section{\texorpdfstring{The first failed tests for $G_1,G_2,G_3$}{The first failed tests for G1, G2, G3}}\label{supp-short}
In each case of \tabref{supp-short}, the prescribed visit to $X$ falls on day zero. The interval extends one day beyond each end of the corresponding block in Figure~3 of the article. The numbers in parentheses give the deadlines.
\begin{displayblock}{table}
\begin{tabular}{@{}ccccccccc@{}}
\toprule
& $A$ & $B$ & $C$ & $D$ & $E$ & $F$ & $X$ & Days\\\midrule
$G_1$ & $oa(3)$ & $ax(3)$ & $oc(4)$ & $od(7)$ & $oe(10)$ & & $ox(140)$ & $[-5,5]$\\
$G_2$ & $oa(2)$ & $db(2)$ & $bx(3)$ & $od(5)$ & $oe(8)$ & & $ox(120)$ & $[-4,4]$\\
$G_3$ & $oa(2)$ & $ab(3)$ & $bc(3)$ & $od(4)$ & $bx(6)$ & $of(19)$ & $ox(60)$ & $[-10,10]$\\
\bottomrule
\end{tabular}
\caption{A visit to $X$ on day zero forces ten days without $E$ in $G_1$, eight without $E$ in $G_2$ and nineteen without $F$ in $G_3$. Each absence violates the corresponding deadline.}\label{tab:supp-short}
\end{displayblock}

\stephead{$G_1$. Ten days without $E$.}
Neither $A$ nor $B$ occurs on day zero. Since they conflict and both have deadline three, each of the pairs $\{-2,-1\},\{-1,1\},\{1,2\}$ contains one visit to each edge. Up to reflection, $A$ occurs at $-1,2$ and $B$ at $-2,1$. In $[-1,2]$ only day 1 remains for $C$. Thus $o$ is occupied throughout $[-1,2]$.

The three days $[-4,-2]$ must serve $A,C,D$ by the windows $[-4,-2],[-3,0],[-4,2]$, respectively. Likewise $[3,5]$ must serve $A,C,D$ by the windows $[3,5],[2,5],[-1,5]$. All three use $o$. Hence $E$ misses the ten days $[-4,5]$.

\stephead{$G_2$. Eight days without $E$.}
The central visit to $X$ forces $A$ on both neighbouring days and $C$ on at least one of them, say day 1 by symmetry. Then $B$ occurs on days 0 and 2, so $D$ misses $[-1,2]$. Its deadline forces visits at $-2,3$ and hence visits to $A$ at $-3,-1,2,4$. Together with $A$ at 1 and $X$ at 0 these occupy $o$ on all eight days $[-3,4]$, excluding $E$.

\stephead{$G_3$. Nineteen days without $F$.}
A day carrying $X$ or $F$ is \emph{special}. As in the tree construction of~\cite{supp-tree}, a special day $t$ forces $A$ on each adjacent day in the block. If the block contains $[t-3,t+3]$, the four-day windows for $D$ force $D$ at $t\pm2$, hence $A$ at $t\pm3$. This leaves only $t,t\pm2$ for $B$ in its three-day windows. Near an endpoint the argument still works in one direction. For example, on $[t-1,t+3]$ the visits to $A$ at $t-1,t+1$ force $D$ at $t+2$ and hence $A$ at $t+3$. Thus $B$ must occur at $t$ and $t+2$.

Since day zero is special, $B$ occurs at $-2,0,2$, forcing $C$ at $-1,1$. Hence $E$ misses $[-2,2]$ and occurs at 3. Now $B$ at 2 and $E$ at 3 force $C$ at 4 and therefore $B$ at 5. Consecutive visits to $B$ would exclude $A$ for two days, so $B$ misses 6.

Among days 1 to 9, the first three carry $A,D,A$. Day 4 cannot be special since $B$ misses it. A special day at 5, 6 or 8 would force $B$ at 3, 4 or 6 respectively, all of which are excluded.

Only days 7 and 9 remain. If either is special, $B$ must occur on both. Together with $B$ at 5 this forces $C$ at 6 and 8. Since $C$ occurs at 4, every day in $[4,9]$ now excludes $E$, a contradiction.

Thus none of days 1 through 9 can be special. By reflection the same holds on the left. The central $X$ excludes $F$, so $F$ misses all nineteen days in $[-9,9]$.
\newpage
\section{\texorpdfstring{Local obstructions for $\alpha$ and $\beta$}{Local obstructions for alpha and beta}}\label{seven}
For the graph in \tabref{seven} (Section~3.1 of the article), no locally valid 39-day block in $\alpha$ can have $B$ at its centre. In $\beta$ no locally valid 37-day block can have $E$ at its centre.
\begin{displayblock}{table}
$\begin{array}{c|rrrrrrr}
      &A&B&C&D&E&F&G\\\hline
 \text{edge} &02&04&13&14&23&24&34\\
 \alpha&2&8&4&5&11&6&3\\
 \beta &2&11&3&4&8&5&6
\end{array}
\qquad
\begin{array}{c}
\text{Maximal matchings}\\[3pt]
 AC,\ BC,\ AD,\ BE,\\
 DE,\ CF,\ AG
\end{array}$
\caption{Each pair of digits denotes an edge. The largest deadline belongs to $E$ in $\alpha$ and to $B$ in $\beta$.}\label{tab:seven}
\end{displayblock}
Adding compatible visits preserves local validity, so each day may be assumed to carry a maximal matching. Since $A$ has deadline two, days without $A$ cannot be consecutive. The \emph{depth} of a day is the number of days on its shorter side. For an edge absent on day zero, the distances to its nearest visits on the left and right sum to at most its deadline. This remains true with a virtual visit one day beyond each end, since all intervening days lie inside the block.

In $\alpha$ a central $B$ requires an $E$ within five days, since $E$ has deadline eleven. The visits on either side of this $E$ limit how far the block can extend. In $\beta$ the roles of $B$ and $E$ are reversed.

\stephead{Separation of $B$ and $E$ in the interior.}
Suppose $BE$ occurs on day zero at depth at least three. Both adjacent days carry $A$ and hence exclude $F$. In $\alpha$, each side needs $G$ within two days. If $F$ occurs at distance two, say on the right, days 1 and 2 carry $AG,CF$. Thus $D$ must occur on day $-1$ or $-2$. These two days must serve $D$ and $G$, so $C$ misses $[-2,1]$.

Otherwise the deadline of six forces $F$ on both days $-3$ and 3. On at least one side, say the right, $C$ occurs within two days. Then $C,G$ fill days 1 and 2. Thus $D$ must occur at $-1$, forcing $G$ at $-2$ and hence at 1. Again $C$ misses $[-2,1]$.

In $\beta$, $F$ occurs at distance two or three on each side and $C$ occurs on at least one adjacent day, say day 1. Since $D$ has deadline four, $C,F,D$ fill days 1 to 3. Thus $G$ and $D$ occupy days $-2$ and $-1$, leaving $[-2,0]$ without $C$. This excludes $BE$ in both assignments at depth at least three.

\stephead{The two sides of $E$ in $\alpha$.}
A visit to $E$ at depth at least six occurs in $DE$. On each side the days are numbered outwards from this visit. Let $b,f$ be the distances to the nearest $B,F$ on one side and $b',f'$ the corresponding distances on the other. The deadlines give
\[
                     b+b'\le8,\qquad f+f'\le6 .
\]
All four distances are at least two, since both adjacent days carry $A$. Thus all four visits lie inside the block. On either side $B$ and $F$ are at least two days apart, since they conflict and both exclude $A$.

If $F$ comes first on both sides, then $b,b'\ge4$, forcing $b=b'=4$ and $f=f'=2$. If $B$ comes first on one side, say $b<f$, then $f\ge4$. Hence $f=4$, $b=2$ and $f'=2$.

On each side day 2 therefore carries $BC$ or $CF$, forcing $G$ on day 1. When $B,F$ occupy days 2 and 4 in either order on a side of length at least thirteen, $G$ is due on day 3. This leaves only day 5 for $D$ in $[1,5]$, forcing $G$ on day 6.
\begin{displayblock}{table}
\alphadays
\caption{Candidate continuations after $DE$ in $\alpha$. The first row cannot extend to day 13.}\label{tab:alpha}
\end{displayblock}
If the first row of \tabref{alpha} extended to day 13, the depth bound would exclude $BE$ through day 10. Since $B,F,D$ are due by day 10 and $E$ by day 11, the visits to $B,F,E$ need three distinct days without $A$ in $[7,11]$. These must be 7, 9 and 11, with $E$ last. Days 8 and 10 must then carry $G$, leaving no day for $D$. Hence a side with $B$ on day 2 has length at most twelve.

\newpage
\stephead{Excluding a central $B$ in $\alpha$.}
At depth at least thirteen, $E$ forces the second row of \tabref{alpha} on both sides. If the right side reaches day 23, $F$ is due on 7 or 8, excluding $B$ and $E$ on both days. The next $E$ occurs on day $h$ with $9\le h\le11$.

More than twelve days precede this second $E$, so $F$ comes first on its left, at $h-2$. If $F$ came first on both sides, $B$ would occur at $h-4$, impossible on days 5 to 7. Thus $B$ comes first on the right, at $h+2$. At most twelve days can follow $h$, so $23\le h+12$ forces $h=11$.

Now $F$ at 9 excludes $B$ on days 8 to 10, and $DE$ at 11 excludes it on 11 and 12. Together with days 5 to 7 this gives eight consecutive days without $B$.

A central $B$ at depth 19 requires an $E$ within five days, at depth at least 14. The second row puts them four days apart, giving $E$ a side of length $19+4=23$, a contradiction.

\stephead{The interval between visits to $B$ in $\beta$.}
For a visit to $B$ at depth at least three, the two distances to $F$ are at least two and sum to at most five. Thus $F$ occurs on day 2 or 3 on each side. Since $B,E,F$ all exclude $A$, this leaves no $E$ within three days. Both distances to $E$ must equal four by its deadline of eight, counting virtual visits.

If day 4 lies in the block, $E$ at 4 forces $F$ at 2. If the side reaches day 7, $F$ is next due on 6 or 7, excluding $B$ and $E$ on days 5 to 7. With at least 14 days on the right, the next $B$ falls on day $h$ with $8\le h\le11$. It has depth at least three, forcing $E$ at $h-4$. Only day 4 is possible, so $h=8$.

Days 2 and 6 carry $F$ and day 4 carries $DE$. The four-day windows for $D$ require it on 1 or 3 and on 5 or 7. The window $[3,5]$ forces $C$ on 3 or 5. If $D$ occurs on 3, then $C$ occurs on 5 and $D$ on 7, leaving no $G$ on days 2 to 7. Reflection excludes $D$ on 5. Thus $D$ occurs on 1 and 7, leaving days 3 and 5 for $C$ and $G$.
\begin{displayblock}{table}
\betadays
\caption{The second row on one side of $B$ and either row on the other give a gap of at least eight days between visits to $G$.}\label{tab:beta}
\end{displayblock}
\stephead{Excluding a central $E$ in $\beta$.}
At depth at least fourteen, \tabref{beta} applies on both sides of $B$. The distances to $G$ sum to at most six, so both are three. If the right side reached day 22, the table would apply again from day 8. The next $G$ after day 3 would fall on day 11 or 13, violating its deadline of six.

A central $E$ at depth 18 forces a $B$ within five days, hence at depth at least 13. The distance must then be four, giving $B$ depth 14 and $18+4=22$ days on one side, a contradiction.
\begingroup
\small
\par\smallskip\noindent\textbf{Use of AI tools.}\enspace
ChatGPT and Codex were used to develop and review the mathematical
arguments, check the references, and prepare the manuscript and
the accompanying scripts.

\par\smallskip\noindent\textbf{License.}\enspace
This supplement is licensed under \href{https://creativecommons.org/licenses/by/4.0/}{CC BY 4.0}. The software is licensed under \href{https://opensource.org/license/mit}{MIT}.
\par\endgroup